\documentclass[12pt,a4paper]{article}
\usepackage{amsmath,amssymb,amsthm}
\usepackage[T1]{fontenc}
\usepackage{lmodern}
\usepackage{geometry,graphicx}
\ifdefined\stockheight\stockheight=\paperheight\fi
\ifdefined\stockwidth\stockwidth=\paperwidth\fi
\usepackage{hyperref}
\hypersetup{hidelinks,pdftitle={Dimensions and projections of graphs of affine recursions in random environments},pdfauthor={Robert Małysz},pdflang={en}}
\allowdisplaybreaks[2]
\newtheorem{theorem}{Theorem}

\newtheorem{maintheorem}{Theorem}

\newtheorem{lemma}{Lemma}[section]
\newtheorem{prop}[lemma]{Proposition}
\theoremstyle{definition}

\numberwithin{equation}{section}
\newcommand{\Gr}{\operatorname{Gr}}
\newcommand{\HH}{\dim_{\mathrm H}}
\newcommand{\BB}{\dim_{\mathrm B}}
\newcommand{\loB}{\underline{\dim}_{\mathrm B}}
\newcommand{\upB}{\overline{\dim}_{\mathrm B}}

\newcommand{\Lip}{\operatorname{Lip}}
\newcommand{\PP}{\mathbb P}
\newcommand{\EE}{\mathbb E}
\newcommand{\R}{\mathbb R}
\newcommand{\Z}{\mathbb Z}
\newcommand{\one}{\mathbf 1}

\newcommand{\cH}{\mathcal H}

\newcommand{\cR}{\mathcal R}
\newcommand{\cC}{\mathcal C}

\newcommand{\cX}{\mathcal X}
\newcommand{\cY}{\mathcal Y}
\newcommand{\prj}{\operatorname{pr}}
\newcommand{\asec}{\alpha_{\mathrm{sec}}}
\newcommand{\alev}{\alpha_{\mathrm{lev}}}
\newcommand{\hrow}{h_{\mathrm{row}}}
\newcommand{\cA}{\mathcal A}

\usepackage{microtype}
\usepackage{bookmark}
\hypersetup{bookmarksopen=false,bookmarksnumbered=true}
\title{Dimensions and projections of graphs of\\affine recursions in random environments}
\author{Robert Ma{\l}ysz\\[0.35em]
{\small Faculty of Mathematics and Information Science, Warsaw University of Technology}\\
{\small Koszykowa 75, 00-662 Warsaw, Poland}\\
{\small\href{mailto:robert.malysz@pw.edu.pl}{\texttt{robert.malysz@pw.edu.pl}}\qquad
\href{https://orcid.org/0009-0008-2687-7632}{ORCID 0009-0008-2687-7632}}}
\date{16 December 2026}
\begin{document}
\maketitle
\begin{abstract}
We determine the Hausdorff and box dimensions of graphs of triangular affine recursions in a random environment shared by all branches at each level. The horizontal ratio is $1/q$, some digits may be missing, and the vertical factors lie in a compact subinterval of $(1/q,1)$. We require a finite-word gap between slopes on a set of environments of positive probability. Almost surely both dimensions equal the zero of the singular value pressure, even when this zero is at or below one. For each fixed law of the column choices, the graph measure and its projections in every direction are exact dimensional on a single set of environments of full probability. We compute their dimensions and identify the horizontal direction as the only possible exception to the common projection formula. The proof combines entropy estimates at the scale of a projected observation with contraction of slopes. When every digit is present, the first grid alone distinguishes affine graphs from those satisfying the pressure formula.

\insert\footins{\small\hsize=\textwidth\noindent \textit{2020 Mathematics Subject Classification.} Primary 28A80, Secondary 37C45.\newline\textit{Key words and phrases.} Random dynamical systems, triangular affine maps, Hausdorff dimension, projections, entropy, Takagi series.\par}
\end{abstract}

\section{Introduction}\label{sec:intro}

Consider a Takagi series in which a random choice at each scale switches the entire oscillation at that scale on or off. A long run of zeros removes fine structure everywhere on the graph at once. How much can such runs reduce the dimension? And if we choose a viewing direction after observing the whole sequence, can we find a projection of unexpectedly small dimension?

These questions lead to recursions in which all branches at the same depth see the same environment. Two length scales compete. The width of a piece is fixed by its depth, while its height depends on the branches chosen along the path. Missing digits can make the horizontal domain so sparse that even the graph has dimension below one. We present Theorems~\ref{allpressure} and~\ref{everyprojection} first because their dimension and projection formulae apply on both sides of this threshold. We then turn to the full-digit case, where Theorem~\ref{fullgrid} gives a test on the first grid without assuming separation.

\paragraph{The recursion.}
Let $e$ be a two-sided sequence of independent, identically distributed rows from a finite alphabet and let $\sigma$ be the left shift. Distinct active digits $c_i(e)$ in base $q$ specify the branches
\[
 F_e\bigl((c_i(e)+x)/q\bigr)=A_i(e)+B_i(e)x+d_i(e)F_{\sigma e}(x).
\]
The uniformly bounded family $F_e$ is jointly measurable. The coefficients and digits may depend on the entire environment, and $1/q<d_-\le d_i(e)\le d_+<1$. Write $G_e$ for the graph over the set $K_e$ coded by the active digits. The values in gaps of $K_e$ play no role.

The expression $F_e(x)+tx$ induces the slope map $t\mapsto(B_i(e)+t/q)/d_i(e)$. We require a fixed length and a positive gap. On a set of environments of positive probability, each slope in a common invariant interval must have two images under words of this length at least that gap apart. The pair may depend on the slope. Exact coincidences between other words are allowed. Section~\ref{sec:chords} identifies the obstruction as a second measurable family of lines transported by all active branches.

\paragraph{Theorem~\ref{allpressure}. Dimensions at all pressures.}
Put $Q=\log_2q$ and $P=\EE\log_2\sum_i d_i(e)$. Thus $P$ measures the average logarithmic growth of the total vertical weight. Almost surely
\[
 \HH G_e=\BB G_e=s_*,
 \qquad
 \begin{cases}
  \EE\log_2\sum_i d_i(e)^{s_*}=0,&P\le0,\\
  s_*=1+P/Q,&P>0.
 \end{cases}
\]
At $P=0$ the two formulae meet at $s_*=1$. Choose columns independently given $e$, using measurable probabilities uniformly bounded away from zero on the active columns at each successive environment. Let $\mu_e$ be the resulting graph measure, $h$ the mean column entropy in bits and $\chi$ the mean of $-\log_2 d_i(e)$ under that law. Almost surely $\mu_e$ is exact dimensional with dimension $\min\{h/\chi,1+(h-\chi)/Q\}$. The maximizing weights are proportional to $d_i(e)^{\min\{1,s_*\}}$.

\paragraph{Theorem~\ref{everyprojection}. All directions in one environment.}
Fix the column law. There is a set of environments of full probability on which the following table holds simultaneously for every $t\in\R$ and for the horizontal coordinate. Exact dimensionality means that the local dimension exists and equals the stated constant at almost every point for the measure in question. Each set entry gives both its Hausdorff and its box dimension.
\[
\begin{array}{c|c|c}
 \pi(x,y) & \dim(\pi_*\mu_e)& \dim(\pi G_e)\\ \hline
 y+tx & \min\{1,h/\chi\} & \min\{1,s_*\}\\
 x & h/Q & \EE\log_q|\cC(e)|
\end{array}
\]
For instance, on the middle-thirds Cantor set take the random Takagi series of Section~\ref{sec:examplesR} with independent equiprobable factors $2/5$ and $1/2$. Its graph has dimension $2/\log_2 5<1$. Every image under $y+tx$ retains that dimension, while the horizontal image has dimension $\log_3 2$.

\paragraph{Theorem~\ref{fullgrid}. A first-grid dichotomy without a separation assumption.}
Suppose that all digits occur. If the first grid lies on the endpoint chord almost surely, almost every graph is a segment. A departure at one node with positive probability forces separation. Thus for independent Bernoulli variables $\varepsilon_n$ with $\Pr(\varepsilon_n=1)=p\in(0,1)$ and $1/2<d<1$, the series
\[
 W_e(x)=\sum_{n\ge0}\varepsilon_n d^n\operatorname{dist}(2^nx,\Z)
\]
has graph dimension $2+\log_2 d$ almost surely. The midpoint detects the departure. The dimension is independent of $p$ even though arbitrarily long runs of omitted terms occur almost surely.

\paragraph{Two steps in the proof.}
The supercritical argument in~\cite[Theorem~1]{combined} uses the surplus $h-\chi$. For Theorem~\ref{allpressure} we estimate the cost of the observed coefficients by comparing their cell masses with the mass of a ball in the stationary projection. This gives the surplus $h-\chi\delta$ in~\eqref{coarseR}, positive whenever $\delta<\min\{1,h/\chi\}$. For Theorem~\ref{everyprojection} we choose the environment using countably many stationary entropy averages. Contraction of the slopes transfers the estimates to each initial slope. A translated dyadic grid lets us compare conditional information with local dimension. The exceptional paths in this last step can depend on the direction.

\paragraph{Related results.}
For a fixed triangular planar system, B\'ar\'any, Hochman and Rapaport~\cite[Proposition~6.6]{bhr} obtain the Lyapunov and affinity dimension formulae and a projection result under the strong open set condition and failure of simultaneous diagonalization. In the autonomous specialization here a sufficiently tall open rectangle over $(0,1)$ works, since the horizontal interiors are disjoint and the coded set meets $(0,1)$. A common fixed slope would simultaneously diagonalize the linear parts. In the random setting the corresponding obstruction is a measurable solution of~\eqref{secondfield}, which need not be constant. B\'ar\'any, Rams and Simon~\cite[Theorems~1.3 and~6.1]{brs} treat piecewise affine repellers and interpolation functions, including unequal horizontal ratios.

B\'ar\'any, K\"aenm\"aki and Kolossv\'ary~\cite{bkk} obtain all-direction projection results for autonomous systems. Their planar set result assumes strong irreducibility and requires no separation of translations. Our matrices preserve the vertical line. The horizontal image in Theorem~\ref{everyprojection} shows why an exceptional direction matters here. Rapaport~\cite[Theorem~1.1]{rapaport} allows diagonal systems with no exact overlaps in each coordinate and with distinct contraction moduli for each pair of coordinates on some branch. The absence of a common second line in our autonomous case prevents a reduction to diagonal matrices.

For fixed linear parts and a fixed projection, Feng and Xie~\cite[Theorem~1.1(iii)]{fx} and Morris and Sert~\cite[Theorem~2(b)]{ms} give dimension formulae for Lebesgue-almost every translation vector under contraction hypotheses. The order of the quantifiers is important. A full-measure set of translations for each fixed projection need not contain the translations of an interpolation problem. Here the rule for the translations is fixed before the choice of the environment, and the conull set in Theorem~\ref{everyprojection} works for every projection.

For non-autonomous affine sets, Urba\'nski~\cite[Theorem~1.1]{urb} and Gu and Miao~\cite[Theorems~2.7 and~2.8]{gm} study typical or random translations. In the random sponges of B\'ar\'any, K\"aenm\"aki and Rams~\cite[Theorem~1.2]{bkr}, the linear parts are diagonal and the contraction vectors are independent across tree vertices and coordinates. In our model all vertices at the same depth use the same environment. The deterministic interpolation problem in~\cite{malysz-nfif} allows vector values and arbitrary linear images. In the present scalar problem both the environment and the incoming slope change the law of the projected tail.

\paragraph{Relation to the earlier preprint.}
The graph and surface bounds in Theorems~\ref{sectionthm} and~\ref{surfaceblocks} build on~\cite[Section~2 and Appendix~A]{combined}. In particular, Theorem~\ref{sectionthm} gives the graph dimension for $P>0$. The main additions are the first-grid dichotomy (Theorem~\ref{fullgrid}), the dimension formula at all pressures (Theorem~\ref{allpressure}) and simultaneous projections (Theorem~\ref{everyprojection}). The slicing argument and the weighted estimate in Section~\ref{sec:slices} also appear in a companion paper on fractal interpolation surfaces. Both proofs are given here.

\paragraph{Methodology.}
In Theorems~\ref{allpressure} and~\ref{everyprojection}, the same choice of column probabilities gives the lower bounds for the graph and all its non-horizontal projections. For the horizontal projection we use uniform probabilities. Finite covers give the upper bounds.

In November and December 2026 the author used ChatGPT and Codex (OpenAI) and Claude (Anthropic) to explore proof strategies and check estimates. Codex helped develop the examples and the return argument in Section~\ref{app:recurrent}. It also helped develop and formalize the proofs of Theorems~\ref{fullgrid}--\ref{everyprojection}.

\section{Random graphs and their dimensions}\label{sec:sections}
\subsection{Notation}\label{sec:prelim}
Write $I=[0,1]$ and $\Gr(F|_K)=\{(x,F(x)):x\in K\}$. We use the maximum metric on Euclidean spaces and write $\Lip(g)$ for the Lipschitz constant of $g$. The symbols $\HH$, $\loB$ and $\upB$ denote Hausdorff, lower box and upper box dimension. When the box dimensions agree we denote their value by $\BB$. To compute them we count half-open grid cubes of side $\varepsilon$ meeting the set and divide the logarithm of this count by $\log(1/\varepsilon)$, taking the lower or upper limit. It suffices to take $\varepsilon=q^{-n}$ since grid cubes of comparable sizes have bounded intersection multiplicity across the two grids. We write $\cH^t_r$ for Hausdorff content using countable covers by sets of diameter at most $r$ and the cost $(\operatorname{diam}U)^t$ for each set $U$. Its limit as $r\downarrow0$ is $\cH^t$. We use natural logarithms unless a base is specified. Entropies are in bits.

\subsection{The recursion and the dimension formula}\label{sec:setting}
\begin{itemize}
\item[\textup{(E1)}] \emph{Rows and environments.} Let $\cR$ be a finite set, whose elements are called \emph{rows}, and let $(\pi_j)_{j\in\cR}$ be a probability vector with $\pi_j>0$ for all $j$. An \emph{environment} is a two-sided sequence $e=(e_n)_{n\in\Z}$ of rows. We write $E=\cR^{\Z}$ for the space of environments, $\PP$ for the product measure on $E$ under which the rows $e_n$ are independent with the law $(\pi_j)$, $\EE$ for the expectation with respect to $\PP$, and $\sigma$ for the left shift, $(\sigma e)_n=e_{n+1}$.
\item[\textup{(E2)}] \emph{Columns.} Fix an integer $q\ge2$ and a finite set $\cC$ of labels. Every environment $e$ has a set $\cC(e)\subset\cC$ of at least two \emph{active columns}. Each active column $i$ has a digit $c_i(e)\in\{0,\ldots,q-1\}$ and a probability $p_i(e)$. Distinct active columns have distinct digits, $\sum_{i\in\cC(e)}p_i(e)=1$, and $p_i(e)\ge p_*$ for a constant $p_*>0$ which does not depend on $e$ and $i$. The set $\cC(e)$, the digits and the probabilities depend measurably on $e$. The map of $I$ which belongs to the active column $i$ is
\[
 l_{e,i}(x)=\frac{c_i(e)+x}{q}.
\]
\item[\textup{(E3)}] \emph{The coded point.} Given $e$, choose columns $i_0,i_1,\ldots$ independently, where $i_n\in\cC(\sigma^ne)$ is chosen with the probabilities $p_i(\sigma^ne)$. The \emph{coded point} is
\[
 \xi_e=\sum_{n=0}^{\infty}q^{-n-1}c_{i_n}(\sigma^ne)\in I,
\]
and $K_e\subset I$ denotes the closed support of its law. Since all probabilities are positive, $K_e$ is the set of all sums of this form with $i_n\in\cC(\sigma^ne)$.
\end{itemize}
If all $q$ digits are active in every environment, then $K_e=I$. We use a two-sided shift to define the incoming slope from past columns. The examples below use coefficients determined by the present and future rows.

\begin{theorem}[Dimension of a random graph]\label{sectionthm}
Assume the setting \textup{(E1)--(E3)}. For every $e\in E$ let $F_e:I\to\R$ be a function such that $(e,x)\mapsto F_e(x)$ is jointly measurable on $E\times I$ and $|F_e(x)|\le C_F$ for a constant $C_F$. Assume the following three conditions.
\begin{enumerate}
\item[\textup{(i)}] \emph{Recursion.} For every environment $e$, every active column $i\in\cC(e)$ and every $x\in I$,
\begin{equation}\label{randomrec}
       F_e(l_{e,i}x)=A_i(e)+B_i(e)\,x+d_i(e)\,F_{\sigma e}(x),
\end{equation}
where the real coefficients $A_i(e)$, $B_i(e)$ and $d_i(e)$ depend measurably on $e$.
\item[\textup{(ii)}] \emph{Domination.} There are constants $d_-$ and $d_+$ such that
\[
 \frac1q<d_-\le d_i(e)\le d_+<1
\]
for every environment $e$ and every active column $i$.
\item[\textup{(iii)}] \emph{Separation of tilts.} Write
\[
 S_{e,i}(t)=\frac{B_i(e)+t/q}{d_i(e)},\qquad
 S_{e,w}=S_{\sigma^{L-1}e,i_{L-1}}\circ\cdots\circ S_{e,i_0}
\]
for an active word $w=i_0\cdots i_{L-1}$ of length $L$ at $e$. There is a symmetric compact interval $J_*\supset[-2qC_F,2qC_F]$ invariant under every active tilt map in every environment. There are an integer $L\ge1$, a constant $\gamma>0$ and a measurable set $B\subset E$ with $\PP(B)>0$ such that
\begin{equation}\label{section:block-gap}
 \max_{u,v}|S_{e,u}(t)-S_{e,v}(t)|\ge\gamma
 \qquad(e\in B,\ t\in J_*),
\end{equation}
where the maximum is over active words of length $L$ at $e$.
\end{enumerate}
Write $G_e=\Gr(F_e|_{K_e})$, $D(e)=\sum_{i\in\cC(e)}d_i(e)$ and $P=\EE\log_2D(e)$. Put
\[
 h=\EE\sum_{i\in\cC(e)}-p_i(e)\log_2p_i(e),\qquad
 \chi=\EE\sum_{i\in\cC(e)}-p_i(e)\log_2d_i(e).
\]
For $\PP$-almost every $e$, both of the following implications hold.
\begin{enumerate}
\item[\textup{(a)}] If $h>\chi$, then
\begin{equation}\label{sectdim}
 \HH G_e\ge 1+\frac{h-\chi}{\log_2q}.
\end{equation}
\item[\textup{(b)}] If $P>0$, then
\[
 \HH G_e=\BB G_e=1+\frac{P}{\log_2q}.
\]
\end{enumerate}
\end{theorem}
Section~\ref{app:sections} proves part~\textup{(a)}, first for $B=E$ and then for an arbitrary separation set of positive probability. The deduction of part~\textup{(b)} below keeps the row law fixed. It uses part~\textup{(a)} for a second choice of column probabilities, so the two implications hold together on the intersection of two sets of full probability.

\paragraph{The hypotheses.}
The number $h$ is the mean entropy of the choice of a column, and $\chi$ is the mean logarithmic rate of the vertical contraction. Both are measured in bits per step. Condition (ii) says that the recursion contracts the vertical direction less than the horizontal one, in which the ratio is $1/q$. Condition (iii) excludes the case of affine functions. If $F_e(x)=\alpha_e+\beta_ex$ for all $e$, then $|\beta_e|\le2C_F$ and $S_{e,i}(-\beta_e)=-\beta_{\sigma e}$ on every active column. Thus all words of any given length send $-\beta_e\in J_*$ to the same point, contrary to \eqref{section:block-gap}. The inequality $h>\chi$ in part~\textup{(a)} says that the columns carry more information than the vertical contraction removes.

No bound on the coefficients is assumed, because it follows from the other hypotheses. Evaluating \eqref{randomrec} at $x=0$ and at $x=1$ bounds $|A_i(e)|$ and $|A_i(e)+B_i(e)|$ by $(1+d_+)C_F$, hence $|B_i(e)|\le2(1+d_+)C_F$. By (ii) the tilt maps are uniformly contracting and have bounded translations, so sufficiently large symmetric intervals are invariant. We require the gap on one such interval containing the indicated secant slopes.

A sufficient condition for \textup{(iii)} with $B=E$ is that there exists a $\Gamma>0$ such that for every $e$ two active columns satisfy $d_i(e)=d_j(e)$ and $|B_i(e)-B_j(e)|\ge\Gamma$. Their tilt maps differ by at least $\Gamma/d_+$ at every point, and hence (iii) holds with $L=1$. More generally, if $J_*=[-M,M]$, the condition with $L=1$ follows from
\[
 \left|\frac{B_i(e)}{d_i(e)}-\frac{B_j(e)}{d_j(e)}\right|
 -\frac{M}{q}\left|\frac{1}{d_i(e)}-\frac{1}{d_j(e)}\right|\ge\gamma
\]
for two active columns in every environment. With a strict uniform margin this inequality persists under small uniform perturbations of the coefficients, provided the domination and invariance conditions are retained.

For example, take $q=2$ with both digits, $(A_0,A_1)=(0,1)$, $(B_0,B_1)=(1,-1)$, $d_0=3/4$ and $d_1=2/3$. Iteration from zero gives continuous sections with zero endpoints and norm at most $4$. Both tilt maps preserve $[-16,16]$, where $S_0(t)-S_1(t)=17/6-t/12\ge3/2$. The same bounds hold for measurable $d_1(e)\in[2/3,7/10]$.

With $M$ equiprobable active columns and common contraction $d(e)$, one has $h=\log_2 M$ and $\chi=-\EE\log_2 d(e)$.

In Section~\ref{app:recurrent} we count visits to the separation set along an arithmetic progression. This uses the ergodicity of every positive power of the Bernoulli shift.

\begin{proof}[Deduction of Theorem~\ref{sectionthm}\,\textup{(b)} from part~\textup{(a)}]
Set $p_i^*(e)=d_i(e)/D(e)$. These probabilities are measurable and bounded below by $d_-/(qd_+)$. All admissible words still have positive probability, so their tilt maps and $K_e$ are unchanged. The row law is fixed, hence the same $B$ has positive probability. For any choice of probabilities in (E2), nonnegativity of relative entropy gives
\[
 h-\chi=P-\EE\sum_{i\in\cC(e)}p_i(e)\log_2\frac{p_i(e)}{p_i^*(e)}\le P.
\]
For $p=p^*$ the relative entropy vanishes, so $h-\chi=P$. When $P>0$, part~\textup{(a)} with these column probabilities gives the required Hausdorff lower bound.

For an admissible word $w=i_0\cdots i_{k-1}$ put $d_w=\prod_{j<k}d_{i_j}(\sigma^j e)$ and let $l_{e,w}$ be the composition of the corresponding horizontal maps in coding order. Iteration of~\eqref{randomrec} gives
\[
 F_e(l_{e,w}x)=A_w+B_w x+d_w F_{\sigma^k e}(x).
\]
Appending a letter $i$ gives $B_{wi}=B_w/q+d_w B_i(\sigma^k e)$, so $B_w/d_w=S_{e,w}(0)$ with the composition order in (iii). Write $J_*=[-M,M]$. By invariance the oscillation over this cylinder is at most $(M+2C_F)d_w$. Its horizontal width is $q^{-k}$ and $q^kd_w\ge1$. Hence the number of squares of side $q^{-k}$ needed to cover $G_e$ is at most
\[
 C q^k\sum_{|w|=k}d_w=C q^k\prod_{j=0}^{k-1}D(\sigma^je).
\]
The product factors because the available columns at time $j$ depend only on $\sigma^je$. The shift is ergodic and $\log_2 D$ is bounded, so the ergodic theorem bounds the upper box dimension by $1+P/\log_2 q$ almost surely. The mesh comparison in Section~\ref{sec:prelim} gives the same bound between consecutive scales. The Hausdorff lower bound proves the claim.
\end{proof}

\subsection{Three examples of separation}\label{sec:examplesR}
\paragraph{A Takagi series with randomly omitted terms.}
For the dyadic series in the Introduction, write $\tau(x)=\operatorname{dist}(x,\Z)$. Uniform convergence gives joint measurability and $C_F=1/(2(1-d))$. The two slopes of the first term in the rescaled coordinate are $\pm\varepsilon_0/2$, and the common tail is $dW_{\sigma e}$. Hence the tilt maps are $t\mapsto(t\pm\varepsilon_0)/(2d)$. They preserve $[-M,M]$ for $M=\max\{4C_F,(2d-1)^{-1}\}$ and differ by $1/d$ on $\{\varepsilon_0=1\}$. Since $K_e=I$ and $P=\log_2(2d)>0$, Theorem~\ref{sectionthm}\,\textup{(b)} gives dimension $2+\log_2d$. No fixed length $L$ works on all of $E$. A block of $L$ zeros has probability $(1-p)^L$ and gives identical tilt maps for all words. Almost surely such blocks occur for every $L$ by independence on disjoint blocks.

\paragraph{A random Takagi series on the Cantor set.}
Let $C$ be the middle-thirds Cantor set, $\tau(x)=\operatorname{dist}(x,\Z)$ and $d:\cR\to(1/3,1)$. Put
\[
 F_e(x)=\sum_{n=0}^{\infty}\tau(3^nx)\prod_{k=0}^{n-1}d(e_k),
\]
with the empty product equal to one. The series converges uniformly in $(e,x)$ since $\max d<1$, so the family is bounded and jointly measurable. Take $q=3$ and the digits $0,2$ with equal probabilities. Then $K_e=C$. By periodicity, for $x\in I$,
\[
 F_e(x/3)=x/3+d(e_0)F_{\sigma e}(x),\qquad
 F_e((2+x)/3)=(1-x)/3+d(e_0)F_{\sigma e}(x).
\]
The tilt maps $t\mapsto(t\pm1)/(3d(e_0))$ differ by $2/(3d(e_0))>2/3$, so (iii) holds with $L=1$. If $\EE\log_3(2d(e_0))>0$, Theorem~\ref{sectionthm}\,\textup{(b)} gives almost surely
\[
 \HH\Gr(F_e|_C)=\BB\Gr(F_e|_C)=1+\EE\log_3(2d(e_0)).
\]
For example, if $d(e_0)$ takes the values $2/5$ and $9/10$ with equal probabilities, the common dimension is $1+\log_3(6/5)$, even though $2d(e_n)<1$ on a set of levels of asymptotic density $1/2$ almost surely.

Condition~(iii) allows exact overlaps between longer compositions of tilt maps. Replace $2/5$ by $\varphi/3$, where $\varphi=(1+\sqrt5)/2$, keeping the probabilities equal. The common dimension is now $1+\tfrac12\log_3(6\varphi/5)$ almost surely. With probability $1/8$, the first three factors all equal $\varphi/3$. On these levels the tilt maps are $S_\pm(t)=(t\pm1)/\varphi$, and $\varphi^2=\varphi+1$ gives
\[
 (S_+\circ S_-\circ S_-)(t)=(S_-\circ S_+\circ S_+)(t)=t/\varphi^3 .
\]
For any continuation of the environment, appending the same signs to both words preserves equality of the two maps. For the four tilt maps obtained from the two factors and two signs, the minimum separation $\Delta_n$ defined in \cite[Section~1.2]{hoch} is therefore zero for every $n\ge3$.

\paragraph{Two-step separation without equal contractions.}
In the following example (iii) fails for $L=1$ and holds for $L=2$. Almost surely, grouping any number of consecutive steps never produces two distinct words with the same vertical contraction.

Take independent fair bits $e_j$, let $q=2$ and use both digits. Put
\[
 X(e)=\sum_{j\ge0}2^{-j-1}e_j,\qquad
 a=\frac34,\qquad b(e)=\frac9{16}\left(\frac{201}{200}\right)^{X(e)}.
\]
Define $F_e$ by
\[
 F_e(x/2)=x+aF_{\sigma e}(x),\qquad
 F_e((1+x)/2)=1-x+b(e)F_{\sigma e}(x).
\]
With zero endpoint values the two branches agree at $1/2$. Iterating from the zero family gives jointly measurable functions continuous in $x$. Since the operator contracts the uniform norm by at most $3/4$, its limit satisfies $|F_e|\le4$. Here $K_e=I$.

Write $b=b(e)$, $b'=b(\sigma e)$ and $b_0=9/16$. The maps
\[
 U(t)=\frac{1+t/2}{a},\qquad V_b(t)=\frac{-1+t/2}{b}
\]
preserve $J=[-16,16]$ for $b_0\le b\le1809/3200$. Every admissible symmetric interval $[-R,R]$ has $R\ge16$, by $V_{b_0}(-R)\ge-R$ in the all-zero environment. The maps agree at $2(a+b)/(a-b)\in[14,2806/197]\subset J$. Thus (iii) fails for $L=1$ on every admissible interval.

For $b=b'=b_0$ the difference $U\circ V_{b_0}-V_{b_0}\circ U$ is the constant $20/27$. On $J$ we have $\|V_b-V_{b_0}\|_\infty\le16/201$, since $|-1+t/2|\le9$. As $U$ has Lipschitz constant $2/3$, the words $10$ and $01$ give
\[
 U(V_b(t))-V_{b'}(U(t))\ge\frac{20}{27}
 -\left(1+\frac23\right)\frac{16}{201}
 =\frac{1100}{1809}>\frac12\qquad(t\in J).
\]

Write $\alpha=\log(3/4)$, $\beta=\log(201/200)>0$. For a word $w$ let $D_w(e)$ be its contraction and define its binary code by $\kappa(\varnothing)=0$, $\kappa(iw)=i+2\kappa(w)$. For some integers $m,n$ depending on $w,e$,
\[
 \log D_w(e)=m\alpha+n\beta+\kappa(w)\beta X(e).
\]
For the empty word take $m=n=0$. Prepending $i$ replaces the pair $(m,n)$ for $w$ at $\sigma e$ by $(m+1+i,n-\kappa(w)e_0)$ for $iw$ at $e$, since $X(\sigma e)=2X(e)-e_0$ even at dyadic endpoints. For words of fixed length the code is injective. Parity recovers the first digit and division by two after its removal recovers the tail code. Thus equal contractions of distinct words of equal length force $X(e)=(p\alpha+q\beta)/(h\beta)$ for integers $p,q,h$ with $h\ne0$. Since $X$ is uniform on $I$, it almost surely avoids this countable set at every integer shift by stationarity, proving the assertion about grouping steps.

Finally $a+b(e)>1$, so Theorem~\ref{sectionthm}\,\textup{(b)} gives almost surely
\[
 \HH\Gr F_e=\BB\Gr F_e
 =1+\int_0^1\log_2\left(\frac34+\frac9{16}
                    \left(\frac{201}{200}\right)^x\right)\,dx .
\]

\subsection{From sections to the surface}\label{sec:slices}
To pass from graphs to surfaces we first record a slicing estimate. Balls in this subsection are closed.

\begin{lemma}[Slicing by a Lipschitz map]\label{slicing}
Let $G$ be a subset of a metric space $\cX$, let $\prj:\cX\to\cY$ be a Lipschitz map into a metric space $\cY$, and let $\mu$ be a Borel probability measure on $\cY$. Assume that
\begin{enumerate}
\item[\textup{(a)}] there are a number $\asec>0$ and a Borel set $\cY_1\subset\cY$ with $\mu(\cY_1)=1$ such that $\HH\bigl(G\cap\prj^{-1}(y)\bigr)\ge\asec$ for every $y\in\cY_1$,
\item[\textup{(b)}] there are numbers $\alev>0$, $C>0$, $r_0>0$ and a Borel set $\cY_0\subset\cY$ with $\mu(\cY_0)>0$ such that
\begin{equation}\label{heightmass}
 \mu(B(y,r))\le C\,r^{\alev}\qquad(y\in\cY_0,\ 0<r<r_0).
\end{equation}
\end{enumerate}
Then $\HH G\ge\asec+\alev$.
\end{lemma}
\begin{proof}
Suppose $\HH G<t+\alev$ for some $0<t<\asec$. Write $L=\max\{1,\Lip(\prj)\}$. For each $n$ cover $G$ by countably many balls of radii $0<r_{nj}<\min\{1/n,r_0/(2L)\}$ with
\begin{equation}\label{slice:cover}
 \sum_j(2r_{nj})^{t+\alev}<2^{-n}.
\end{equation}
If the projection of the $j$th ball meets $\cY_0$, take a ball $V_{nj}$ of radius $2Lr_{nj}$ centred at such a point. Otherwise put $V_{nj}=\varnothing$. For $y\in\cY_0$,
\begin{equation}\label{slice:phi}
 \cH^t_{2/n}(G\cap\prj^{-1}(y))\le\varphi_n(y)
 :=\sum_j (2r_{nj})^t\one_{V_{nj}}(y).
\end{equation}
The function $\varphi_n$ is Borel. By~\eqref{heightmass} and~\eqref{slice:cover}, $\int\varphi_n\,d\mu\le CL^{\alev}2^{-n}$. Thus $\varphi_n\to0$ almost everywhere. At any such point in $\cY_0\cap\cY_1$, a set of positive measure, the slice has zero $t$-dimensional measure, contradicting (a).
\end{proof}

We apply Lemma~\ref{slicing} to levels coded by the rows of Theorem~\ref{sectionthm}.

\begin{theorem}[Dimension bound for a surface with separated rows]\label{surfaceblocks}
Assume the hypotheses of Theorem~\ref{sectionthm} for the row law $(\pi_j)$, the inequality $h>\chi$ and the following three conditions.
\begin{enumerate}
\item[\textup{(a)}] \emph{Level maps.} For every row $j\in\cR$ a map $\psi_j:I\to I$ is given which is a similarity of ratio $1/q$, that is, $|\psi_j(y)-\psi_j(y')|=|y-y'|/q$ for all $y,y'\in I$.
\item[\textup{(b)}] \emph{Separation.} There is a nonempty compact set $Y\subset I$ such that $\psi_j(Y)\subset Y$ for all $j\in\cR$ and $\psi_j(Y)\cap\psi_{j'}(Y)=\varnothing$ for $j\ne j'$.
\item[\textup{(c)}] \emph{The sections lie on $G$.} For $e\in E$ let $y(e)$ be the unique point of the intersection of the nested compact sets $\psi_{e_0}\circ\cdots\circ\psi_{e_{n-1}}(Y)$, $n\ge1$, so that
\begin{equation}\label{level:shift}
 y(e)=\psi_{e_0}\bigl(y(\sigma e)\bigr).
\end{equation}
A set $G\subset I^2\times\R$ is given such that, for $\PP$-almost every $e$,
\[
 \bigl\{(x,y(e),F_e(x)):x\in K_e\bigr\}\subset G .
\]
\end{enumerate}
Then
\begin{equation}\label{surface:formula}
 \HH G\ \ge\ 1+\frac{\hrow+h-\chi}{\log_2q},
 \qquad\text{where}\qquad\hrow=-\sum_{j\in\cR}\pi_j\log_2\pi_j .
\end{equation}
In particular, if the $r=|\cR|$ rows have equal probability, if every environment has $M$ active columns of equal probability, and if $d_i(e)=d$ for a constant $d$, then $\HH G\ge1+\log_q(rMd)$.
\end{theorem}
\begin{proof}
Let $\mu$ be the law of the coded level $y(e)$. The coding is continuous since agreement on the first $n$ rows gives distance at most $q^{-n}$. By~\eqref{sectdim} and (c), the section of $G$ at $y(e)$ contains an isometric copy of a graph of Hausdorff dimension at least $\asec=1+(h-\chi)/\log_2q$ almost surely. This holds on a Borel set of levels of full $\mu$-measure. Indeed, take compact subsets of the good environments with probabilities tending to one and form the union of their images. For a single row this proves the claim.

Otherwise put $c_Y=\min_{i\ne j}\operatorname{dist}(\psi_i(Y),\psi_j(Y))>0$. If two codes first differ at index $m$, their common prefix gives
\begin{equation}\label{level:sep}
 |y(e)-y(e')|\ge c_Y q^{-m}.
\end{equation}
By~\eqref{level:sep}, the ball of radius $c_Yq^{-n}$ can meet only levels sharing the first $n$ digits. Hence
\[
 \mu(B(y(e),c_Yq^{-n}))\le\prod_{j=0}^{n-1}\pi_{e_j}.
\]
Fix $0<\alpha<\hrow/\log_2q$. By the strong law the product is at most $q^{-n\alpha}$ for all sufficiently large $n$ almost surely. Choose a compact set of positive probability on which one starting index suffices. On its image, taking $c_Yq^{-n-1}<r\le c_Yq^{-n}$ gives $\mu(B(y,r))\le(q/c_Y)^\alpha r^\alpha$ for all sufficiently small $r$. Lemma~\ref{slicing} applied to projection onto the level gives $\HH G\ge\asec+\alpha$. Let $\alpha\uparrow\hrow/\log_2q$. In the uniform case substitute $\hrow=\log_2r$, $h=\log_2M$ and $\chi=-\log_2d$.
\end{proof}

For applications to blocks it suffices to know lower bounds on the contractions indexed by row and column.

\begin{prop}[Choice of the probabilities]\label{weighted}
In the setting \textup{(E1)--(E3)}, suppose that the set of active columns depends only on the row $e_0$, so that $\cC(e)=\cC_{e_0}$ for finite sets $\cC_j$, $j\in\cR$. Let positive numbers $a_{ji}$ be given for $j\in\cR$ and $i\in\cC_j$, and let the numbers $d_i(e)\in(0,1)$, defined for $e\in E$ and $i\in\cC(e)$, depend measurably on $e$ and satisfy
\begin{equation}\label{weighted:lower}
 d_i(e)\ge a_{ji}\qquad\text{whenever }e_0=j\text{ and }i\in\cC_j .
\end{equation}
Put
\[
 S=\sum_{j\in\cR}\sum_{i\in\cC_j}a_{ji},\qquad\pi_j=\frac1S\sum_{i\in\cC_j}a_{ji},\qquad
 p_i(e)=\frac{a_{ji}}{\sum_{i'\in\cC_j}a_{ji'}}\quad\text{for }e_0=j .
\]
Then the numbers $\hrow$, $h$ and $\chi$ defined in Theorems~\textup{\ref{sectionthm}} and~\textup{\ref{surfaceblocks}} satisfy
\begin{equation}\label{weighted:ineq}
 \hrow+h-\chi\ge\log_2S\qquad\text{and}\qquad h-\chi\ge\log_2\frac{S}{|\cR|}.
\end{equation}
Suppose $S>|\cR|$ and the hypotheses of Theorem~\ref{sectionthm} and conditions \textup{(a)--(c)} of Theorem~\ref{surfaceblocks} hold for these probabilities. In particular, $\PP(B)>0$ and the almost-sure inclusion in~\textup{(c)} refer to the product row law with weights $(\pi_j)$. Then
\begin{equation}\label{weighted:dim}
 \HH G\ge1+\log_qS .
\end{equation}
\end{prop}
\begin{proof}
For arbitrary positive row probabilities $\pi_j$ and positive column laws $p_{i\mid j}$ depending only on the current row, put $P_{ji}=\pi_jp_{i\mid j}$ and $P^*_{ji}=a_{ji}/S$. The entropy chain rule and~\eqref{weighted:lower} give
\[
 \hrow+h-\chi\ge \sum_{j,i}P_{ji}\log_2(a_{ji}/P_{ji})
 =\log_2 S-D(P\,\|\,P^*).
\]
Here $D(P\,\|\,P^*)=\sum_{j,i}P_{ji}\log_2(P_{ji}/P^*_{ji})$ is relative entropy. By Gibbs' inequality the right side is maximized uniquely at $P=P^*$, precisely the proposed probabilities. Now $\hrow\le\log_2|\cR|$ gives~\eqref{weighted:ineq}. When $S>|\cR|$ we have $h>\chi$, and the finitely many positive conditional probabilities are uniformly bounded below. Thus~\eqref{surface:formula} gives~\eqref{weighted:dim}.
\end{proof}
The optimization concerns the guaranteed bound from the array $(a_{ji})$. The actual entropy surplus can be larger.

\subsection{A test on the first grid and a dichotomy}\label{sec:chords}

We now assume that every digit is active in every environment. Relabel the columns by digit. No continuity of $F_e$ is assumed. Write
\[
 \Delta_e=F_e(1)-F_e(0),\quad R_e(x)=F_e(x)-F_e(0)-x\Delta_e,
 \quad J_i(e)=R_e((i+1)/q)-R_e(i/q).
\]
The increments have sum zero. Thus a point of the first grid lies off the endpoint chord if and only if $\max_i J_i(e)>0$.

\begin{maintheorem}[Full digits]\label{fullgrid}
Assume all hypotheses of Theorem~\ref{sectionthm} except \textup{(iii)}, including joint measurability and uniform boundedness of the family $F_e$. Suppose that all $q$ digits are active in every environment. Exactly one of the following alternatives holds.
\begin{enumerate}
\item[\textup{(a)}] We have $\max_i J_i(e)=0$ almost surely, and for almost every $e$ the function $F_e$ is affine on $I$ and $\HH G_e=\BB G_e=1$.
\item[\textup{(b)}] We have $\PP\{\max_i J_i(e)>0\}>0$, and for almost every $e$
\[
             \HH G_e=\BB G_e=1+\frac{\EE\log_2 D(e)}{\log_2 q}>1.
\]
\end{enumerate}
There is no separation hypothesis in this statement.
\end{maintheorem}

\begin{proof}
\emph{Vanishing increments.} In case \textup{(a)} all the $J_i$ vanish on a common conull set for every forward shift of $e$. On that set $R_e$ vanishes at all first-level nodes. The difference $R_e((i+x)/q)-d_i(e)R_{\sigma e}(x)$ is affine in $x$ by \eqref{randomrec} and vanishes at both endpoints. It therefore vanishes identically. All digits are available, so iteration gives $\|R_e\|_\infty\le 2C_F d_+^n$ for every $n$. Thus $R_e=0$. The graph is a nontrivial line segment.

\emph{A quantitative gap.} In case \textup{(b)} fix $\varepsilon>0$ with $\PP(A)>0$ for $A=\{\max_i J_i\ge\varepsilon\}$. Such an $\varepsilon$ can be taken from the sequence $1/(n+1)$. Choose the common invariant interval $J_*=[-M,M]$ with
\[
 M\ge \max\{2q C_F,\,4 C_F/(d_- -1/q)\},
 \qquad \kappa=(qd_-)^{-1}<1.
\]
The coefficient bound following Theorem~\ref{sectionthm} gives invariance. Starting at $t\in J_*$, centre the incoming slope by setting $z=t+\Delta_e$. After digit $i$ the new centred slope is
\begin{equation}\label{centered}
 S_{e,i}(t)+\Delta_{\sigma e}
 =\frac{J_i(e)}{d_i(e)}+\frac{z}{q d_i(e)}.
\end{equation}
Indeed, subtracting the endpoint equations for this digit gives
$J_i(e)=B_i(e)+d_i(e)\Delta_{\sigma e}-\Delta_e/q$.

Put $U=M+2C_F$. At each step there is a digit with nonpositive increment and another with nonnegative increment. By \eqref{centered}, always choosing a nonpositive increment produces a centred slope at most $\kappa^L U$ after $L$ steps. Choosing nonnegative increments for $L-1$ steps gives a centred slope at least $-\kappa^{L-1}U$. If $\sigma^{L-1}e\in A$, finish the latter word with a digit for which $J_i\ge\varepsilon$. Since $d_i<1$, its final centred slope is at least $\varepsilon-\kappa^L U$. Both words end in the same environment. Consequently
\[
 \max_{|u|=|v|=L}|S_{e,u}(t)-S_{e,v}(t)|
       \ \ge\ \varepsilon-2\kappa^L U .
\]
Choose $L$ with $2\kappa^L U\le\varepsilon/2$. Condition \textup{(iii)} follows with $B=\sigma^{-(L-1)}A$ and $\gamma=\varepsilon/2$, since $\PP(B)=\PP(A)$. Finally $K_e=I$ and $D(e)\ge qd_->1$, so Theorem~\ref{sectionthm}\,\textup{(b)} applies.
\end{proof}

\paragraph{A geometric criterion with arbitrary digit sets.}
Assume all hypotheses of Theorem~\ref{sectionthm} except \textup{(iii)}. Missing digits are allowed. The linear part of the branch from $\sigma e$ to $e$ is
\[
 M_i(e)=\begin{pmatrix}q^{-1}&0\\ B_i(e)&d_i(e)\end{pmatrix}.
\]
It always transports the vertical line to itself. For any common invariant interval $J_*$ as above, condition \textup{(iii)} fails precisely when there is a measurable $t:E\to J_*$ such that, for almost every $e$,
\begin{equation}\label{secondfield}
 S_{e,i}(t(e))=t(\sigma e) \quad\text{for all active }i .
\end{equation}
In geometric terms the second family of lines is $\ker(t(e),1)$, since
$(t(e),1)M_i(e)=d_i(e)(S_{e,i}(t(e)),1)$.

\begin{proof}
Equation~\eqref{secondfield} makes all words of any fixed length agree at $t(e)$ on a common conull set. Conversely put
\[
 g_n(e)=\min_{z\in J_*}\max_{|u|=|v|=n}|S_{e,u}(z)-S_{e,v}(z)|.
\]
Continuity in $z$ allows a countable dense set in computing the infimum, so $g_n$ is measurable. Failure of \textup{(iii)} gives $g_n=0$ almost surely for each $n$. Intersect over $n$ and all integer shifts. Let $Q_e$ be the tilt map of the least active digit. The nested intervals
$Q_{\sigma^{-1}e}\circ\cdots\circ Q_{\sigma^{-n}e}(J_*)$ shrink to a single measurable point $t(e)$, with $Q_e(t(e))=t(\sigma e)$. Since $g_{n+1}(\sigma^{-n}e)=0$, some incoming slope makes all words of length $n+1$ agree. Follow the selected digits for $n$ steps. The slope reached lies in the displayed interval, and all final maps agree there. Letting $n$ tend to infinity proves~\eqref{secondfield}.
\end{proof}

The criterion also covers any measurable real solution of~\eqref{secondfield} initially given without a bound. Under the shift its distance from $J_*$ decreases by a factor at most $\kappa=(qd_-)^{-1}<1$. By stationarity this finite distance vanishes almost surely. A measurable transported line field is either vertical almost surely or transverse almost surely, since invertible triangular maps preserve verticality in both directions and the base is ergodic. Thus \textup{(iii)} is equivalent to uniqueness of the transported line field modulo null sets.

\paragraph{Why missing digits matter.}
A graph over a proper coded set can be non-affine while~\eqref{secondfield} holds. Take one environment, $q=5$, digits $0,2,4$, $d=2/5$, and
\[
 F((i+x)/5)=dF(x)+(1-d)\mathbf1_{\{i=4\}} .
\]
Prescribe $F(0)=0$, $F(1)=1$ and interpolate linearly over the gaps between active intervals. These endpoints determine the gap values at their boundaries, so the resulting operator on continuous functions with the prescribed endpoints is a contraction. On $K$ the values at $0,2/5,1$ are $0,0,1$. Yet all tilts agree and $D=6/5>1$.

Here one can compute both dimensions directly. Write $\alpha=\log(5/2)/\log 5$, $Z=2^\alpha+1$ and $G=\Gr(F|_K)$. Then
\begin{equation}\label{missingdims}
 \HH G=\frac{\log Z}{\log(5/2)}
 <\BB G=\frac{\log(3/2)}{\log5}+\frac{\log2}{\log(5/2)}
 <1+\frac{\log(6/5)}{\log5}.
\end{equation}
To see this, group the digits by their vertical branch $r=0,1$, of respective multiplicities $m_0=2$, $m_1=1$. At scale $5^{-n}$ specify the first $n$ digits and the first $k=\lceil n/\alpha\rceil$ vertical branches. The resulting sets have diameter at most $5^{-n}$ in the maximum metric. Distinct sets are separated by at least $c5^{-n}$ with $c>0$ independent of $n$, by the gaps in the horizontal and vertical systems. Thus $3^n2^{k-n}$ sets give the box formula.

Assign vertical probabilities $m_r^\alpha/Z$ and choose uniformly within each branch, independently at successive times. Write $A_j=\sum_{i=1}^j\log m_{r_i}$. The logarithm of the mass of the set at scale $n$ containing a given path is
\[
              -k\log Z+\alpha A_k-A_n .
\]
The last two terms sum to $o(n)$ almost surely by the strong law, giving the Hausdorff lower bound by separation. For any path and any $\eta>0$ there are arbitrarily large $n$ with $\alpha A_k-A_n\ge-\eta n$. Otherwise $A_k/k\le A_n/n-\eta/2$ eventually, and iterating $n\mapsto k$ contradicts nonnegativity. At the first such $n$ beyond a prescribed threshold the selected sets form a disjoint cover, since the partitions refine. Each has mass at least $Z^{-1}5^{-n(\log Z/\log(5/2)+\eta/\log5)}$. Summing and letting $\eta\downarrow0$ proves the upper bound. Strict concavity of $x^\alpha$ gives the first strict inequality in~\eqref{missingdims}. For the second, the right-hand side minus the middle term is $(2\alpha-1)\log 2/\log(5/2)>0$, since $(5/2)^2>5$ gives $\alpha>1/2$.

\section{Proof of Theorem~\ref{sectionthm}}\label{app:sections}
Throughout Sections~\ref{app:strategy}--\ref{app:graph} we assume the hypotheses of Theorem~\ref{sectionthm} with $B=E$ and $h>\chi$. The letter $C$ denotes constants which depend only on the data of the theorem, that is, on $q$, $p_*$, $d_-$, $d_+$, $C_F$, $L$, $\gamma$ and $\operatorname{diam} J_*$. Section~\ref{app:recurrent} proves part~\textup{(a)} for arbitrary measurable $B$ with $\PP(B)>0$ and specifies the dependence of the constants. Throughout this section $B(z,r)$ denotes the open ball with centre $z$ and radius $r$.

\subsection{Strategy and standing notation}\label{app:strategy}
\paragraph{Strategy.}
Fix an environment $e$. The choice of the columns defines a measure on the graph of $F_e$. A typical word of $n$ columns carries the mass $2^{-nh+o(n)}$ and has the vertical contraction $2^{-n\chi+o(n)}$. To estimate the mass of a ball on the graph we also need the distribution of the ordinate inside the cylinder of that word. When the recursion \eqref{randomrec} is used to remove the word, the function $F_e$ is replaced by a function of the form $F_{e'}(x)+\vartheta x$, where the number $\vartheta$ depends on the removed columns. We call $\vartheta$ a \emph{tilt} and the law of $F_{e'}(\xi_{e'})+\vartheta\,\xi_{e'}$ a \emph{tilted projection}. The proof has four parts.
\begin{enumerate}
\item[\textup{(1)}] The tilted projections form a stationary family, and almost all of them are exact dimensional with a common dimension $\delta\in[0,1]$ (Section~\ref{app:proj}).
\item[\textup{(2)}] The separation in \eqref{section:block-gap} gives the family of the affine observations of the graph an entropy which grows at the rate $h$, while only the rate $\chi$ is needed to locate their scale. From this we extract, with positive probability, a \emph{noise} measure of positive entropy (Sections~\ref{app:stop} to~\ref{app:noisesec}).
\item[\textup{(3)}] A tilted projection is, at small scales and up to small errors, a mixture of convolutions of another tilted projection, the \emph{signal}, with the noise. Its entropy bounds the entropy of these convolutions from above (Section~\ref{app:budgetsec}).
\item[\textup{(4)}] If $\delta<1$, the inverse theorem of Hochman shows that convolution with the noise increases the entropy of the signal by a definite amount. This contradicts (3), so $\delta=1$ (Section~\ref{app:inverse}). The theorem then follows from the mass distribution principle (Section~\ref{app:graph}).
\end{enumerate}

\paragraph{Entropy.}
For a Borel probability measure $\mu$ on $\R$ or on $\R^3$ and an integer $m\ge0$ let $H_m(\mu)=-\sum_Q\mu(Q)\log_2\mu(Q)$, where $Q$ runs through the half-open dyadic intervals, respectively cubes, of side $2^{-m}$. In the entropy differences below we assume $H_0(\mu)<\infty$. This holds in particular for boundedly supported measures. A dyadic interval of level zero has $2^m$ descendants at level $m$, and a cube in $\R^3$ has $2^{3m}$, so all the entropies in these differences are finite. We write
\[
 \bar H_m(\mu)=\frac{H_m(\mu)}{m}\quad(m\ge1),\qquad H_{\ell,m}(\mu)=H_{\ell+m}(\mu)-H_\ell(\mu)\quad(\ell,m\ge0).
\]
The number $H_{\ell,m}(\mu)$ is the conditional entropy of the partition of level $\ell+m$ given the partition of level $\ell$. For a measure on $\R$ it lies between $0$ and $m$, and for a measure on $\R^3$ between $0$ and $3m$. We use the following standard facts. A translation, or a dilation by a factor which is bounded above and away from zero, changes $H_m$ by at most a constant, because each cell of one partition meets a bounded number of cells of the image of the other. The same holds if the point which is observed is moved by at most a constant times $2^{-m}$. Finally, entropy is concave, and for a mixture $\mu=\sum_jc_j\mu_j$ we have $H_{\ell,m}(\mu)\ge\sum_jc_jH_{\ell,m}(\mu_j)$.

\paragraph{Words of columns.}
Let $e$ be an environment. A \emph{word of length $n$ at $e$} is a sequence $w=i_0\cdots i_{n-1}$ with $i_m\in\cC(\sigma^me)$ for $0\le m<n$. For such a word we put
\[
 l_w=l_{e,i_0}\circ l_{\sigma e,i_1}\circ\cdots\circ l_{\sigma^{n-1}e,i_{n-1}},\qquad
 p_w=\prod_{m=0}^{n-1}p_{i_m}(\sigma^me),\qquad d_w=\prod_{m=0}^{n-1}d_{i_m}(\sigma^me).
\]
Thus $l_w$ maps $I$ onto an interval of length $q^{-n}$, the number $p_w$ is the probability that the first $n$ columns chosen in \textup{(E3)} form the word $w$, and $d_w$ is the vertical contraction of $w$. By (ii), $d_-^{\,n}\le d_w\le d_+^{\,n}$.

\subsection{Stationary tilted projections}\label{app:proj}
\paragraph{The tilt maps.}
Let $i$ be an active column of $e$ and $\vartheta\in\R$. By \eqref{randomrec}, for $x\in I$,
\[
 F_e(l_{e,i}x)+\vartheta\,l_{e,i}(x)=\Bigl(A_i(e)+\frac{\vartheta\,c_i(e)}{q}\Bigr)+d_i(e)\Bigl(F_{\sigma e}(x)+S_{e,i}(\vartheta)\,x\Bigr),
\]
where
\[
 S_{e,i}(\vartheta)=\frac{B_i(e)+\vartheta/q}{d_i(e)} .
\]
Thus a tilt $\vartheta$ at $e$ becomes the tilt $S_{e,i}(\vartheta)$ at $\sigma e$ when the column $i$ is removed. The map $S_{e,i}$ is affine with the derivative $1/(q\,d_i(e))$, which lies in $[\kappa_-,\kappa_+]$ with
\[
 \kappa_-=\frac1{q\,d_+},\qquad\kappa_+=\frac1{q\,d_-}<1 .
\]
The numbers $|B_i(e)|/d_i(e)$ are bounded by $2(1+d_+)C_F/d_-$. We use the common invariant interval $J_*$ from hypothesis (iii). For a word $w=i_0\cdots i_{n-1}$ at $e$ and $\vartheta\in J_*$ we write
\[
 \vartheta_w=S_{\sigma^{n-1}e,i_{n-1}}\circ\cdots\circ S_{e,i_0}(\vartheta).
\]
Iterating the identity above we obtain, for $x\in I$,
\begin{equation}\label{app:aff}
 F_e(l_wx)+\vartheta\,l_w(x)=a_w+d_w\bigl(F_{\sigma^ne}(x)+\vartheta_w\,x\bigr),
\end{equation}
which defines the number $a_w$. The functions in the parentheses are bounded by $C_F+\max J_*$ uniformly in all parameters.

\paragraph{The stationary process.}
We extend the choice of the columns to negative times. Let $\hat E$ be the space of the pairs $\hat e=(e,(i_n)_{n\in\Z})$ with $i_n\in\cC(\sigma^ne)$, and let $\hat\PP$ be the probability measure on $\hat E$ under which $e$ has the law $\PP$ and, given $e$, the columns $i_n$ are independent and $i_n$ has the probabilities $p_i(\sigma^ne)$. The shift $\hat\sigma(e,(i_n))=(\sigma e,(i_{n+1}))$ preserves $\hat\PP$. It is ergodic, because $(\hat E,\hat\PP,\hat\sigma)$ is a factor of the Bernoulli shift formed by the rows together with independent uniform random variables which are used to choose the columns.

For $\hat e\in\hat E$ the limit
\[
 \vartheta(\hat e)=\lim_{m\to\infty}S_{\sigma^{-1}e,i_{-1}}\circ\cdots\circ S_{\sigma^{-m}e,i_{-m}}(0)
\]
exists, because the maps contract $J_*$ by factors at most $\kappa_+$. It satisfies $\vartheta(\hat\sigma\hat e)=S_{e,i_0}(\vartheta(\hat e))$. We call it the \emph{stationary tilt}. It depends only on $e$ and on the columns $i_n$ with $n<0$. Given $e$, it is therefore independent of the columns $i_n$ with $n\ge0$.

A \emph{state} is a pair $\omega=(e,\vartheta)$ with $e\in E$ and $\vartheta\in J_*$. Let $\Pi$ be the law of the state $\omega(\hat e)=(e,\vartheta(\hat e))$ under $\hat\PP$, and define $\eta_e$ for each $e$ as the image of the product law of the past columns under the limit above. This fixes a version of the conditional tilt law at every $e$. For a state $\omega=(e,\vartheta)$ the \emph{tilted projection} $\nu_\omega$ is the law of the random variable
\[
 \Xi=F_e(\xi_e)+\vartheta\,\xi_e ,
\]
where $\xi_e$ is the coded point of \textup{(E3)}. For a word $w$ of length $n$ at $e$ we write $\omega_w=(\sigma^ne,\vartheta_w)$. If the first $n$ columns of $\xi_e$ form the word $w$, then $\xi_e=l_w(\xi')$, where $\xi'$ has the law of $\xi_{\sigma^ne}$. By \eqref{app:aff},
\begin{equation}\label{app:decomp}
 \nu_\omega=\sum_{|w|=n}p_w\,\bigl(a_w+d_w\,\nu_{\omega_w}\bigr),
\end{equation}
where $a+d\,\nu$ denotes the image of $\nu$ under $z\mapsto a+dz$. If $\omega$ has the law $\Pi$ and the word $w$ of a fixed length $n$ is chosen with the probabilities $p_w$, then $\omega_w$ has the law $\Pi$ again, by the stationarity of $\hat\PP$.

\begin{lemma}[Dimension of the stationary projections]\label{app:dim}
There is a number $\delta\in[0,1]$ such that for $\Pi$-almost every state $\omega$ the measure $\nu_\omega$ is exact dimensional of dimension $\delta$, that is,
\[
 \lim_{r\to0}\frac{\log_2\nu_\omega(B(z,r))}{\log_2r}=\delta\qquad\text{for }\nu_\omega\text{-almost every }z .
\]
Moreover $\int|\bar H_m(\nu_\omega)-\delta|\,d\Pi(\omega)\to0$ as $m\to\infty$.
\end{lemma}
\begin{proof}
\emph{Idea.} The mass of a ball for $\nu_\omega$ is compared with the mass of the corresponding ball for the projection after one column has been removed. The logarithm of the ratio is a stationary sequence, and the ergodic theorem applies. This is the argument for the projection-entropy formula of Feng and Hu~\cite[Theorem~2.8]{fh} for a conformal iterated function system. Here the state records in addition the environment and the incoming tilt.

\emph{Step 1: one column.} Let the state $\omega=(e,\vartheta)$ have the law $\Pi$, and let $\Xi$ be the observed ordinate. For an active column $i$ let $\nu^{(i)}$ be the part of $\nu_\omega$ which belongs to the event that the first column is $i$. By \eqref{app:decomp} with $n=1$, $\nu^{(i)}$ is the image of $p_i(e)\,\nu_{\omega_i}$ under an affine map with the derivative $d_i(e)$, and $\nu_\omega=\sum_i\nu^{(i)}$. Along the sampled first column $i$ we put
\[
 g_r=\log_2\frac{\nu^{(i)}(B(\Xi,r))}{\nu_\omega(B(\Xi,r))},\qquad g=\log_2\frac{d\nu^{(i)}}{d\nu_\omega}(\Xi).
\]
By the differentiation theorem for measures on the line, $g_r\to g$ almost surely as $r\to0$. For every fixed $r_0>0$ the function $\sup_{0<r\le r_0}|g_r|$ is integrable. Indeed, for each $i$ the set of the centres which admit a ball $B$ with $\nu^{(i)}(B)<2^{-t}\nu_\omega(B)$ has $\nu^{(i)}$-mass at most $C2^{-t}$, by the covering theorem with bounded multiplicity on the line, and there are at most $q$ columns. Since the balls are open, the supremum may be taken over rational radii, which gives the measurability.

\emph{Step 2: telescoping.} Let $r_0$ be larger than the diameter of the supports of all the measures $\nu_\omega$. Let $i_0,i_1,\ldots$ be the sampled columns and $d_{j,n}=\prod_{m=j}^{n-1}d_{i_m}(\sigma^me)$. By Step~1, applied successively at the states which are reached after $j$ columns, and since a ball of radius $r_0$ has full mass,
\begin{equation}\label{app:telescope}
 -\log_2\nu_\omega\bigl(B(\Xi,r_0\,d_{0,n})\bigr)=\sum_{j=0}^{n-1}\Bigl[-\log_2p_{i_j}(\sigma^je)+g_{r_0d_{j,n}(\hat e)}(\hat\sigma^{\,j}\hat e)\Bigr].
\end{equation}

\emph{Step 3: the ergodic theorem.} Fix $k\ge1$. For $j\le n-k$ we have $d_{j,n}\le d_+^{\,k}$, so replacing $g_{r_0d_{j,n}}$ by $g$ in \eqref{app:telescope} changes the term by at most $\sup_{r\le r_0d_+^k}|g_r-g|$, evaluated along the shifted path. The last $k$ terms, divided by $n$, tend to zero almost surely, because an integrable stationary sequence is $o(n)$ at time $n$ by the Borel--Cantelli lemma. By the ergodic theorem and then by dominated convergence as $k\to\infty$, the right side of \eqref{app:telescope} divided by $n$ tends almost surely to $h+\mathbb E_{\hat\PP}g$. On the other hand $-\frac1n\log_2d_{0,n}\to\chi$ almost surely, and consecutive radii $r_0d_{0,n}$ have bounded ratios. Hence the local dimension of $\nu_\omega$ at $\Xi$ is almost surely equal to
\[
 \delta=\frac{h+\mathbb E_{\hat\PP}g}{\chi}.
\]
Disintegrating with respect to the state we obtain the exact dimensionality for $\Pi$-almost every $\omega$. Since $\nu_\omega$ is a measure on the line, $\delta\in[0,1]$.

\emph{Step 4: entropy.} Let $r=2^{-m}$. For a boundedly supported probability measure $\nu$ on the line, $H_m(\nu)$ differs from $\int-\log_2\nu(B(z,r))\,d\nu(z)$ by at most $\log_23$. To see this, compare the ball with the cell which contains $z$ and its two neighbours, and use Jensen's inequality for the ratios of the mass of the three cells to the mass of the middle cell. The supports of the measures $\nu_\omega$ are uniformly bounded, so they meet at most $C2^m$ cells, and the cells whose information exceeds $mt$ have total mass at most $C2^{-m(t-1)}$. This gives the uniform integrability of the functions $-\frac1m\log_2\nu_\omega(B(z,2^{-m}))$. Together with Step~3 it gives $\bar H_m(\nu_\omega)\to\delta$ for almost every $\omega$, and the uniform bound $\bar H_m(\nu_\omega)\le1+C/m$ gives the convergence in the mean.
\end{proof}

\subsection{Stopping times}\label{app:stop}
The vertical contraction can vary among words of the same length. To compare measures at a given scale $2^{-\ell}$ we stop the choice of the columns when the vertical contraction first falls below $2^{-\ell}$. Let a state $\omega=(e,\vartheta)$ be given and let $i_0,i_1,\ldots$ be the sampled columns. For an integer $\ell\ge0$ let
\[
 n_\ell=\min\{n\ge0:\ -\log_2d_{0,n}\ge\ell\}.
\]
The word $w=i_0\cdots i_{n_\ell-1}$ is called the word \emph{stopped at the level $\ell$}. It satisfies
\begin{equation}\label{app:stopped}
 d_-\,2^{-\ell}\le d_w\le2^{-\ell}.
\end{equation}
The stopped words at a given level form a partition of the set of the infinite sequences of columns, and given the stopped word the later columns are chosen as in \textup{(E3)}. Hence \eqref{app:decomp} holds for the stopped words in place of the words of length $n$. We write $\omega_{n_\ell}$ for the state which is reached at the stopping time.

\begin{lemma}[Stopped states]\label{app:stoplemma}\leavevmode
\begin{enumerate}
\item[\textup{(i)}] For every nonnegative measurable function $g$ of the state and every $n\ge1$,
\begin{equation}\label{app:dom}
 \frac1n\sum_{\ell=0}^{n-1}\EE\,g(\omega_{n_\ell})\le C\int g\,d\Pi ,
\end{equation}
where the expectation is taken over an initial state with the law $\Pi$ and over the sampled columns. The same holds, with a constant multiplied by $C'$, if the law of the initial state is at most $C'\Pi$.
\item[\textup{(ii)}] For every state $\omega$ and all integers $\ell,m\ge0$,
\begin{equation}\label{app:lowerinc}
       H_{\ell,m}(\nu_\omega)\ge\EE_\omega\,H_m\bigl(\nu_{\omega_{n_\ell}}\bigr)-C ,
\end{equation}
where $\EE_\omega$ is the expectation over the columns sampled from the state $\omega$.
\end{enumerate}
\end{lemma}
\begin{proof}
(i) By (ii) of Theorem~\ref{sectionthm}, each factor $d_i(e)$ lies in $[d_-,d_+]$. Hence a given time $n$ equals $n_\ell$ for at most $1+\lceil-\log_2d_-\rceil$ values of $\ell$, and $n_\ell\le1+\ell/(-\log_2d_+)$. The left side of \eqref{app:dom} is therefore at most a constant times the average of $\EE\,g(\omega_{n'})$ over the deterministic times $n'\le1+n/(-\log_2d_+)$, where $\omega_{n'}$ is the state after $n'$ columns. By stationarity each of these expectations equals $\int g\,d\Pi$.

(ii) By \eqref{app:decomp} for the words stopped at the level $\ell$, the measure $\nu_\omega$ is the mixture of the measures $a_w+d_w\nu_{\omega_w}$ with the weights $p_w$. By the concavity of the conditional entropy, $H_{\ell,m}(\nu_\omega)$ is at least the mean of $H_{\ell,m}(a_w+d_w\nu_{\omega_w})$. By \eqref{app:stopped} and the uniform bound for the supports, the measure $a_w+d_w\nu_{\omega_w}$ is supported by an interval of length at most $C2^{-\ell}$, so its entropy at the level $\ell$ is at most $C$, and its entropy at the level $\ell+m$ differs from $H_m(\nu_{\omega_w})$ by at most $C$.
\end{proof}

\subsection{Regularity of the law of the tilt}\label{app:tilt}
The separation in \eqref{section:block-gap} enters the proof through the following property of the stationary tilt. It says that the tilt is not concentrated on small sets, uniformly in the environment.

\begin{lemma}[H\"older bound for the tilt]\label{app:holder}
There are constants $\theta>0$ and $C$ such that for every environment $e$, every $x\in\R$ and every $0<r\le1$,
\begin{equation}\label{app:slope}
       \eta_e\bigl(B(x,r)\bigr)\le C\,r^\theta .
\end{equation}
\end{lemma}
\begin{proof}
\emph{Step 1: two separated images.} Choose $k_*\ge L$ so large that $\kappa_+^{k_*-L}\operatorname{diam}J_*<\gamma/4$. For a fixed environment $e$, consider the times $-k_*,\ldots,-1$. Choose any active word $v$ for the first $k_*-L$ times. Its tilt map sends $J_*$ into an interval $J_v\subset J_*$ of diameter less than $\gamma/4$. Choose $t\in J_v$. By \eqref{section:block-gap} at the environment $\sigma^{-L}e$, there are two active words $u_1,u_2$ of length $L$ such that $|S_{\sigma^{-L}e,u_1}(t)-S_{\sigma^{-L}e,u_2}(t)|\ge\gamma$. Both word maps have Lipschitz constant at most one. For any two points in $J_v$, their images under the respective maps differ by at least $\gamma-2\operatorname{diam}J_v>\gamma/2$. Thus the images of $J_*$ under the tilt maps of $vu_1$ and $vu_2$ are at distance greater than $\gamma/2$.

\emph{Step 2: the recursion.} Let $\bar\eta(r)=\sup_{e,x}\eta_e(B(x,r))$. For $r<\gamma/4$, at least one of these two images misses the ball $B(x,r)$. Given $e$, each active word of length $k_*$ has probability at least $p_*^{k_*}$, and it is independent of the earlier columns. The derivative of the tilt map of such a word is at least $\kappa_-^{k_*}$, so the preimage of a ball of radius $r$ is contained in a ball of radius $r/\kappa_-^{k_*}$. Conditioning on the last $k_*$ columns, and dropping the word whose image misses the ball, gives
\[
 \bar\eta(r)\le(1-p_*^{k_*})\,\bar\eta(r/\kappa_-^{k_*})\qquad(0<r<\gamma/4).
\]
Since $0<1-p_*^{k_*}<1$ and $0<\kappa_-^{k_*}<1$, iteration gives the asserted power bound, with constants independent of $e$.
\end{proof}

\subsection{Entropy of the coefficients}\label{app:coeff}
We now describe the affine observations and show that they carry more entropy than is needed to determine their scale.

\paragraph{Affine observations.}
Fix $k\ge1$. Let the state $\omega=(e,\vartheta)$ have the law $\Pi$ and let $w$ be the word of the first $k$ sampled columns. We call the integer
\[
 j=\lfloor-\log_2d_w\rfloor
\]
the \emph{bin} of $w$. It depends on $e$ and $w$ but not on $\vartheta$. Put $e'=\sigma^ke$, and let $\cA_w$ be the affine function on $\R^2$ given by
\[
 \cA_w(x,y)=a_{w,0}+a_{w,1}\,x+a_{w,2}\,y,\qquad
 \mathbf a_w=(a_{w,0},a_{w,1},a_{w,2})=2^j\bigl(a_w,\ d_w\vartheta_w,\ d_w\bigr).
\]
By \eqref{app:aff}, if the first $k$ columns of $\xi_e$ form the word $w$ and $\xi_e=l_w(\xi')$, then
\begin{equation}\label{app:obs}
 2^j\,\Xi=\cA_w\bigl(\xi',F_{e'}(\xi')\bigr).
\end{equation}
Thus $2^j\Xi$ is the value of the affine function $\cA_w$ at a point of the graph of $F_{e'}$. By the definition of the bin,
\begin{equation}\label{app:coefbounds}
 \tfrac12<a_{w,2}\le1,\qquad|a_{w,1}|\le C,\qquad|a_{w,0}|\le C\,2^j .
\end{equation}
For a fixed state $\omega$ and a fixed bin $j$ we denote by $\Theta$ the conditional law of the vector $\mathbf a_w\in\R^3$, by $\mu_{\omega,j}$ the conditional law of $\Xi$, and by $\hat\nu_{\omega,j}$ the conditional law of $2^j\Xi$, given that the bin of $w$ is $j$. Thus $\nu_\omega=\sum_j\Pr(j\mid\omega)\,\mu_{\omega,j}$.

\begin{lemma}[Entropy of the coefficients]\label{app:coefflemma}
Let $a_*$ be an integer with $\theta\,(a_*-\log_2q)>2\log_2q$, where $\theta$ is the exponent of Lemma~\textup{\ref{app:holder}}, and put $R_k=a_*k$. Then
\begin{equation}\label{app:wordinfo}
 \EE\,H_0(\Theta)\le k\chi+C\qquad\text{and}\qquad\EE\,H_{R_k}(\Theta)\ge kh-o(k)\quad(k\to\infty).
\end{equation}
\end{lemma}
\begin{proof}
\emph{The coarse entropy.} By \eqref{app:coefbounds} the first coordinate of $\mathbf a_w$ meets at most $C2^j$ cells of side $1$, and the other two coordinates meet at most $C$ cells. Hence $H_0(\Theta)\le j+C$. Since $j\le-\log_2d_w$ and the mean of $-\log_2d_w$ is $k\chi$, the first estimate follows.

\emph{The fine entropy.} Let $w$ and $u$ be two different words of length $k$ at $e$ with the same bin $j$. Evaluating \eqref{app:aff} at $x=0$ and multiplying by $2^j$ we get $\cA_w(0,F_{e'}(0))=2^j(F_e(l_w0)+\vartheta\,l_w0)$, and similarly for $u$. If the vectors $\mathbf a_w$ and $\mathbf a_u$ lie in the same cell of side $2^{-R_k}$, then
\[
 \bigl|F_e(l_w0)-F_e(l_u0)+\vartheta\,(l_w0-l_u0)\bigr|\le C\,2^{-R_k-j}.
\]
The points $l_w0$ and $l_u0$ are different points of the grid of mesh $q^{-k}$, so $|l_w0-l_u0|\ge q^{-k}$. Hence $\vartheta$ lies in an interval of length at most $C2^{-R_k}q^k$, which is determined by $e$, $w$ and $u$. Given $e$, the tilt has the law $\eta_e$, and the words and their bins do not depend on the tilt. By Lemma~\ref{app:holder} the union of these intervals over all pairs of words has $\eta_e$-mass at most
\[
 C\,q^{2k}\bigl(2^{-a_*k}q^{k}\bigr)^{\theta},
\]
which tends to zero as $k\to\infty$, uniformly in $e$, by the choice of $a_*$. For every other tilt the bin and the cell of side $2^{-R_k}$ determine the word. On the exceptional set the conditional entropy of the word is at most $k\log_2q$, so its contribution to the mean is $o(k)$. Before the bin is disclosed, the mean entropy of the word is $kh$. The bin takes at most $Ck$ values, so disclosing it costs at most $\log_2(Ck)$ bits. This proves the second estimate.
\end{proof}

\paragraph{The experiment.}
In the rest of the proof we consider the following random experiment, which depends on the integers $k$ and $n$. Its probability and expectation are denoted by $\Pr$ and $\EE$.
\begin{itemize}
\item[\textup{(X1)}] A history $\hat e\in\hat E$ is chosen with the law $\hat\PP$. It determines the environment $e$ and the state $\omega=\omega(\hat e)$.
\item[\textup{(X2)}] Independently, a sequence of independent uniform random variables is chosen, with the law $\mathbb Q$. They are used to sample columns from the state $\omega$. The first $k$ of them give a word $w_0$ of length $k$ at $e$, the \emph{representative}. We write $j$ for its bin and $e'=\sigma^ke$.
\item[\textup{(X3)}] Independently, an integer $\ell$ is chosen uniformly in $\{0,\ldots,R_k-1\}$.
\item[\textup{(X4)}] Let $Q$ be the dyadic cube of side $2^{-\ell}$ which contains $\mathbf a_{w_0}$, and let $\zeta$ be the law $\Theta$ of the state $\omega$ and the bin $j$, conditioned on $Q$. Thus $\zeta$ is the conditional law of the coefficient vector of the word of the first $k$ columns when only its bin and the cube are disclosed. Given the bin and the cube, the representative $w_0$ has exactly the conditional law of a word with this bin and this cube. It is used only as a reference point in the cube.
\end{itemize}
We call the history $\hat e$, the first $k$ uniform random variables and the integer $\ell$ the \emph{data of \textup{(X1)--(X4)}}. They determine the state $\omega$, the representative $w_0$, its bin $j$, the cube $Q$ and the measure $\zeta$. The uniform random variables which follow the first $k$ are independent of these data.

\begin{lemma}[Cells of large entropy]\label{app:cells}
There are constants $\beta>0$ and $\varpi>0$ such that for every $n\ge1$ and every sufficiently large $k$, depending on $n$,
\[
 \Pr\bigl\{H_{\ell+n}(\zeta)>\beta n\bigr\}>\varpi .
\]
For every fixed integer $\ell_0$ the same holds, with a smaller constant $\varpi$, for the probability of the event that in addition $\ell\ge\ell_0$.
\end{lemma}
\begin{proof}
For fixed $\omega$, $j$ and $\ell$ the mean of $H_{\ell+n}(\zeta)$ over the cube is the conditional entropy $H_{\ell,n}(\Theta)$. The sum of $H_{\ell,n}(\Theta)=H_{\ell+n}(\Theta)-H_\ell(\Theta)$ over $0\le\ell<R_k$ telescopes. Since $H_\ell(\Theta)$ is nondecreasing in $\ell$ and increases by at most $3$ at each step,
\[
 \sum_{\ell=0}^{R_k-1}H_{\ell,n}(\Theta)\ge n\,H_{R_k}(\Theta)-n\,H_0(\Theta)-3n^2 .
\]
Dividing by $nR_k$, taking the expectation and using Lemma~\ref{app:coefflemma} we get
\[
 \EE\,\frac{H_{\ell+n}(\zeta)}{n}\ge\frac{h-\chi}{a_*}-o(1)-\frac{3n}{a_*k}\qquad(k\to\infty).
\]
The right side is positive for large $k$ since $h>\chi$, and $0\le H_{\ell+n}(\zeta)/n\le3$, because $\zeta$ is supported by a cube of side $2^{-\ell}$. The first assertion follows with $\beta=(h-\chi)/(4a_*)$. The event $\ell<\ell_0$ has probability $\ell_0/R_k$, which tends to zero as $k\to\infty$. This gives the second assertion.
\end{proof}

\subsection{Recovering an affine function from four points of the graph}\label{app:four}
The entropy of Lemma~\ref{app:cells} is an entropy of coefficient vectors. The convolution structure of Section~\ref{app:budgetsec} involves the values of the affine functions at points of the graph. The next lemma shows that four suitable points of the graph determine the three coefficients. This is the second place where the separation in \eqref{section:block-gap} is used.

\begin{lemma}[Four cylinders]\label{app:fourlemma}
There are an integer $k_0\ge2$ and constants $\varpi_0>0$ and $C$ with the following property. For every environment $e'$ there are four words $u_1,\ldots,u_4$ of length $k_0$ at $e'$ such that for all points $z_m=(x_m,F_{e'}(x_m))$ with $x_m\in l_{u_m}(I)$, $1\le m\le4$, and every affine function $\cA(x,y)=a_0+a_1x+a_2y$,
\[
 |a_0|+|a_1|+|a_2|\le C\sum_{m=1}^{4}|\cA(z_m)| .
\]
Each word $u_m$ has probability $p_{u_m}\ge\varpi_0$.
\end{lemma}
\begin{proof}
\emph{Step 1: four exact points.} In any environment $a$ we can choose two points of $K_a$ whose codings begin with different active columns and continue with the same columns. Their abscissas differ by at least $1/q$. Choose such a pair in $K_{e'}$, and let $m$ be the slope of the secant of $\Gr(F_{e'}|_{K_{e'}})$ through the pair. Then $|m|\le2qC_F$ and hence $-m\in J_*$. Choose another such pair $x'_1,x'_2$ in $K_{\sigma^Le'}$ and denote its secant slope by $m'$.

For an active word $w$ of length $L$ at $e'$, the two points with abscissas $l_w(x'_1),l_w(x'_2)$ belong to the coded graph in environment $e'$. Their abscissas differ by at least $q^{-(L+1)}$. If $m_w$ is their secant slope, then \eqref{app:aff}, applied with tilt $-m$, gives
\[
 m_w-m=q^L d_w\bigl(m'+S_{e',w}(-m)\bigr).
\]
By \eqref{section:block-gap}, two word maps have values at $-m$ separated by at least $\gamma$. At least one of the corresponding numbers $m'+S_{e',w}(-m)$ has absolute value at least $\gamma/2$. For this word we have
\[
 |m_w-m|\ge(qd_-)^L\gamma/2.
\]
Use the two original graph points and the two points in this word as the four exact points. The difference quotients of $\cA$ along the two secants are $a_1+a_2m$ and $a_1+a_2m_w$. Each is bounded in absolute value by $q^{L+1}$ times the sum of the absolute values of $\cA$ at the four points. Subtracting these quotients and using the preceding separation bounds $|a_2|$ by a constant times that sum. The first quotient, together with $|m|\le2qC_F$, bounds $|a_1|$. Any one of the four values then bounds $|a_0|$, because the graph has bounded coordinates. All constants are uniform in the environment.

\emph{Step 2: cylinders.} The estimate of Step~1 remains true, with a larger constant, if each of the four points of the graph is moved by at most a small constant $c_1>0$. By \eqref{app:aff} with $\vartheta=0$, the part of the graph of $F_{e'}$ over $l_u(I)$ has diameter at most $Cd_+^{\,|u|}$ for every word $u$. We choose $k_0\ge L+1$ so large that this is less than $c_1$ for $|u|=k_0$, and we let $u_1,\ldots,u_4$ be the words formed by the first $k_0$ columns of the codings of the four points of Step~1. Their probabilities are at least $\varpi_0=p_*^{\,k_0}$.
\end{proof}

\subsection{A noise of positive entropy}\label{app:noisesec}
We continue the experiment \textup{(X1)--(X4)} of Section~\ref{app:coeff}.
\begin{itemize}
\item[\textup{(X5)}] Using the uniform random variables which follow those of $w_0$, sample columns in the environment $e'$ from the state $\omega_{w_0}$, and let $u$ be the word stopped at the level $\ell$ in the sense of Section~\ref{app:stop}. Put $x_u=l_u(0)$, and let $\omega'$ be the state which is reached from $\omega$ by the word $w_0u$.
\end{itemize}
Let $\cA_0=\cA_{w_0}$. The \emph{noise} $\tilde\zeta$ is the law of the number
\[
 \frac{(\cA-\cA_0)\bigl(x_u,F_{e'}(x_u)\bigr)}{a_{w_0,2}\,d_u},
\]
where the coefficient vector of $\cA$ has the law $\zeta$. The \emph{signal} is the tilted projection $\nu_{\omega'}$. The coefficient vectors of $\cA$ and $\cA_0$ lie in the same cube of side $2^{-\ell}$, and $a_{w_0,2}\,d_u$ lies between $d_-2^{-\ell-1}$ and $2^{-\ell}$ by \eqref{app:coefbounds} and \eqref{app:stopped}. Hence the noise is supported by an interval of length at most $C$.

\paragraph{Measurability.}
All quantities of the experiment depend measurably on the history $\hat e$, the uniform random variables and $\ell$. Indeed, for fixed $k$ and $\ell$ the words $w_0$ and $u$ have bounded lengths, so there are finitely many possible sequences of column labels. For each of them the numbers $p_w$, $d_w$, $a_w$ and $\vartheta_w$ are measurable functions of the state, by the measurability assumptions in \textup{(E2)} and in Theorem~\ref{sectionthm}. Hence the bin, the cube, the atoms of the measures $\zeta$ and $\tilde\zeta$ and the weights of these atoms are measurable. For a dyadic interval $D$ and a real number $a$ the number $\nu_\omega(D-a)$ is a measurable function of $(\omega,a)$, by Fubini's theorem and the joint measurability of $(e,x)\mapsto F_e(x)$. The number $(\nu_{\omega'}*\tilde\zeta)(D)$ is a finite sum of such numbers multiplied by the weights of the atoms of $\tilde\zeta$. Consequently the entropies $H_n(\tilde\zeta)$, $H_n(\nu_{\omega'})$ and $H_n(\nu_{\omega'}*\tilde\zeta)$ are measurable. This justifies the expectations and the use of Markov's inequality below.

\begin{lemma}[The noise]\label{app:noiselemma}
There are constants $\beta_1>0$ and $\varpi_1>0$ and, for every $n$, an integer $\ell_0(n)\ge n$ such that for all sufficiently large $n$ and all sufficiently large $k$, depending on $n$,
\begin{equation}\label{app:noise}
     \Pr\bigl\{\bar H_n(\tilde\zeta)>\beta_1\ \text{and}\ \ell\ge\ell_0(n)\bigr\}>\varpi_1 .
\end{equation}
\end{lemma}
\begin{proof}
\emph{Step 1: the choice of $\ell_0(n)$.} A word stopped at the level $\ell$ has at least $\ell/(-\log_2d_-)$ letters. We choose $\ell_0(n)\ge n$ so large that for $\ell\ge\ell_0(n)$ every such word has at least $k_0$ letters, where $k_0$ is the integer of Lemma~\ref{app:fourlemma}.

\emph{Step 2: from coefficients to values.} Fix the data of \textup{(X1)--(X4)} and suppose that $H_{\ell+n}(\zeta)>\beta n$. Let $u_1,\ldots,u_4$ be the words of Lemma~\ref{app:fourlemma} for the environment $e'$, and let $z_m$ be a point of the graph of $F_{e'}$ over $l_{u_m}(I)$ for $1\le m\le4$. For a vector with the law $\zeta$ consider the four numbers $2^{\ell}(\cA-\cA_0)(z_m)$. By Lemma~\ref{app:fourlemma} the four cells of side $2^{-n}$ which contain these numbers determine the cube of side $2^{-\ell-n}$ which contains the coefficient vector, up to a bounded number of possibilities. Hence the entropies at the level $n$ of the laws of these four numbers have a sum of at least $H_{\ell+n}(\zeta)-C$. It follows that, for large $n$, at least one of the four words $u_m$ has the following property: for \emph{every} point $z$ of the graph over $l_{u_m}(I)$ the law of $2^{\ell}(\cA-\cA_0)(z)$ has entropy at least $\beta n/5$ at the level $n$. Otherwise we could choose in each of the four cylinders a point which violates this bound, and the sum would be less than $H_{\ell+n}(\zeta)-C$. A change of the representative $\cA_0$ within the cube translates these laws and changes their entropies by at most $C$.

\emph{Step 3: the probability.} Let $\ell\ge\ell_0(n)$. By Step~1 the stopped word $u$ of \textup{(X5)} has at least $k_0$ letters. The word $u$ is sampled with the uniform random variables which follow the first $k$, and these are independent of the data of \textup{(X1)--(X4)}. Hence, given these data, the first $k_0$ letters of $u$ form the word $u_m$ of Step~2 with probability $p_{u_m}\ge\varpi_0$, and then the point $(x_u,F_{e'}(x_u))$ lies on the graph over $l_{u_m}(I)$. The noise is the law of $2^{\ell}(\cA-\cA_0)(x_u,F_{e'}(x_u))$ divided by the number $2^{\ell}a_{w_0,2}d_u$, which lies between $d_-/2$ and $1$. Such a dilation changes the entropy at the level $n$ by at most $C$. Together with Lemma~\ref{app:cells} this gives \eqref{app:noise} with $\beta_1=\beta/6$ and $\varpi_1=\varpi\,\varpi_0$, for large $n$. The event in \eqref{app:noise} is measurable by the paragraph on measurability above. No measurable choice of the index $m$ is needed, since the event of Step~2 has been described without it.
\end{proof}

\subsection{The entropy budget}\label{app:budgetsec}
We now show that the entropy of the convolution of the signal with the noise is bounded, on the average, by the entropy of the tilted projections themselves.

\paragraph{Freezing the observation.}
Fix a state $\omega=(e,\vartheta)$, a bin $j$, a level $\ell\ge n$ and a dyadic cube $Q$ of side $2^{-\ell}$ of positive $\Theta$-mass, and let $\zeta$ be the law $\Theta$ conditioned on $Q$. Two kinds of information about the first $k$ columns have to be kept apart. If only the bin and the cube are disclosed, then by \eqref{app:obs} the number $2^j\Xi$ has the conditional law of
\[
 \cA\bigl(\xi',F_{e'}(\xi')\bigr),
\]
where the coefficient vector of $\cA$ has the law $\zeta$, the point $\xi'$ has the law of $\xi_{e'}$, and the two are independent. If the word of the first $k$ columns is disclosed, its coefficient vector is one fixed point of $Q$. We use the first description for the law of $2^j\Xi$, and we use a fixed word only as a reference point.

Let $w_0$ be any word of length $k$ at $e$ with the bin $j$ and with $\mathbf a_{w_0}\in Q$, put $\cA_0=\cA_{w_0}$, and let $u$ be a word at $e'$ stopped at the level $\ell$. On the event that the first columns of $\xi'$ form the word $u$ we have $\xi'=l_u(\xi'')$, where the point $\xi''$ is coded by the columns which follow $u$ and is independent of $\cA$. We write $\cA=\cA_0+(\cA-\cA_0)$. By \eqref{app:aff} the first part is
\[
 \cA_0\bigl(l_u\xi'',F_{e'}(l_u\xi'')\bigr)=\text{constant}+a_{w_0,2}\,d_u\,\Xi' ,
\]
where $\Xi'$ has the law $\nu_{\omega'}$ of the signal, and $\omega'$ is the state which is reached from $\omega$ by the word $w_0u$. In the second part we replace the point $(l_u\xi'',F_{e'}(l_u\xi''))$ by the point $(x_u,F_{e'}(x_u))$. The two coefficients of $\cA-\cA_0$ which multiply $x$ and $y$ are at most $2^{-\ell}$ in absolute value, and the part of the graph over $l_u(I)$ has diameter at most $Cd_u\le C2^{-\ell}$, by \eqref{app:aff} and because $q^{-|u|}\le d_u$. The replacement therefore changes the value by at most $C2^{-2\ell}$, which is at most $C2^{-\ell-n}$ for $\ell\ge n$. Write $X=2^j\Xi$ for the original observation and $Y_{w_0}$ for the observation after this replacement. Given $j,Q,u$, the law of $Y_{w_0}$ is a translate of
\[
 a_{w_0,2}\,d_u\,\bigl(\nu_{\omega'}*\tilde\zeta\bigr),
\]
that is, of the convolution of the signal with the noise, dilated by a factor comparable to $2^{-\ell}$. Its support has diameter at most $C2^{-\ell}$. This holds for every reference word $w_0$ in the cube, with the signal and the noise which belong to $w_0$ and $u$.

The measure $\hat\nu_{\omega,j}$ is the mixture, over $Q$ and $u$, of the conditional laws of $X$. Since $|X-Y_{w_0}|\le C2^{-\ell-n}$, each dyadic cell of depth $\ell+n$ for either observation meets only a bounded number of possible cells for the other. Their entropies at that depth differ by at most a constant. The same holds at depth $\ell$, where the conditional law of $Y_{w_0}$ has bounded entropy by the support estimate above. Applying concavity of $H_{\ell,n}$ to the mixture of the conditional laws of $X$, as in Lemma~\ref{app:stoplemma}\,(ii), we find that for every choice of one reference word in each cube the mean of $H_n(\nu_{\omega'}*\tilde\zeta)$ over the cubes and the stopped words is at most $H_{\ell,n}(\hat\nu_{\omega,j})+C$. We average this inequality over the reference words, taking in each cube the word $w_0$ with its conditional law given the bin and the cube. By \textup{(X4)} the result is the expectation in the experiment, in which the cube, the representative and the stopped word have exactly this joint law. Thus for $\ell\ge n$ and for fixed $\omega$ and $j$
\begin{equation}\label{app:frozen}
      \EE\bigl[H_n(\nu_{\omega'}*\tilde\zeta)\mid\omega,j,\ell\bigr]\le H_{\ell,n}(\hat\nu_{\omega,j})+C .
\end{equation}

\paragraph{Averaging over the scales.}
The right side of \eqref{app:frozen} involves the measure $\hat\nu_{\omega,j}$, which is $\mu_{\omega,j}$ dilated by $2^j$. A dilation by $2^j$ moves the dyadic partitions by exactly $j$ levels, so $H_{\ell,n}(\hat\nu_{\omega,j})=H_{\ell+j,n}(\mu_{\omega,j})$. Put
\[
 \ell_k=\lfloor k\chi\rfloor,\qquad\lambda_t(j)=\frac{H_{t,n}(\mu_{\omega,j})}{n}\in[0,1].
\]
The average of $\lambda_{\ell+j}(j)$ over $0\le\ell<R_k$ differs from the average of $\lambda_{\ell+\ell_k}(j)$ by at most $|j-\ell_k|/R_k$, because a shift of the range of summation by one replaces one term by another one in $[0,1]$. At a common scale $t$ the concavity of the conditional entropy gives
\[
 \sum_j\Pr(j\mid\omega)\,\lambda_t(j)\le\frac{H_{t,n}(\nu_\omega)}{n},
\]
because $\nu_\omega=\sum_j\Pr(j\mid\omega)\mu_{\omega,j}$. The sum of $H_{t,n}(\nu_\omega)$ over $\ell_k\le t<\ell_k+R_k$ telescopes, and each boundary term costs at most one bit per level.

To record the order of the integrations, for a fixed history $\hat e$ let
\[
 m_{k,n}(\hat e)=\frac1{R_k}\sum_{\ell=n}^{R_k-1}\int\bar H_n\bigl(\nu_{\omega'}*\tilde\zeta\bigr)\,d\mathbb Q
\]
be the mean, over the uniform random variables and over the levels $\ell\ge n$, of the normalized entropy of the convolution. For a fixed $\ell$ there are finitely many representatives and stopped words, so the integrand takes finitely many values and the integral is well defined. It is a measurable function of $\hat e$ by the paragraph on measurability in Section~\ref{app:noisesec}. By \eqref{app:frozen} and the two estimates above,
\begin{equation}\label{app:major}
 m_{k,n}(\hat e)\le U_{k,n}(\hat e):=
 \frac{H_{\ell_k+R_k}(\nu_{\omega(\hat e)})-H_{\ell_k}(\nu_{\omega(\hat e)})+n+
       \sum_{|w|=k}p_w\,|j(w)-\ell_k|}{R_k}+\frac Cn ,
\end{equation}
where $j(w)$ is the bin of $w$. The function $U_{k,n}$ is measurable and integrable. Since $-\frac1k\log_2d_w\to\chi$ in the mean, the mean of $|j(w)-\ell_k|/R_k$ tends to zero as $k\to\infty$. By Lemma~\ref{app:dim} the mean of $(H_{\ell_k+R_k}-H_{\ell_k})(\nu_\omega)/R_k$ tends to $\delta$. Hence, for every fixed $n$,
\begin{equation}\label{app:budget}
 \limsup_{k\to\infty}\int U_{k,n}\,d\hat\PP\le\delta+\frac Cn .
\end{equation}

\paragraph{The signal.}
It remains to control the signal $\nu_{\omega'}$. For this purpose the representative $w_0$ was chosen at random. For fixed $\omega$ and $\ell$, choosing the bin, the cube and then $w_0$ as in \textup{(X4)} reproduces the law of a word of length $k$ sampled from $\omega$. Hence, when $\omega$ has the law $\Pi$, the state $\omega_{w_0}$ has the law $\Pi$, for every $\ell$. From this state the word $u$ is sampled with the original probabilities and stopped at the level $\ell$. Averaging over $\ell$ and using Lemma~\ref{app:stoplemma}\,(i), we see that the law of the state $\omega'$, averaged over the experiment, is at most $C\Pi$, with a constant which does not depend on $n$ and $k$. Note that this average is over all outcomes of the experiment and not only over the event of \eqref{app:noise}.

Put
\[
 \mathrm{err}_m=\int\bigl|\bar H_m(\nu_\omega)-\delta\bigr|\,d\Pi(\omega),
\]
which tends to zero by Lemma~\ref{app:dim}. Then
\begin{equation}\label{app:signal}
 \EE\,\bigl|\bar H_n(\nu_{\omega'})-\delta\bigr|\le C\,\mathrm{err}_n,\qquad
 \EE\,\frac1n\sum_{t=0}^{n-1}\Bigl(\delta-\frac{H_{t,m}(\nu_{\omega'})}{m}\Bigr)_{\!+}\le C\,\mathrm{err}_m+\frac Cm .
\end{equation}
The first inequality follows from the domination of the law of $\omega'$. For the second, let $g(\omega)=|\bar H_m(\nu_\omega)-\delta|$. By Lemma~\ref{app:stoplemma}\,(ii) and Jensen's inequality, the deficit $(\delta-H_{t,m}(\nu_{\omega'})/m)_+$ is at most the mean of $g$ at the state which is reached from $\omega'$ by a word stopped at the level $t$, plus $C/m$. Averaging over $t<n$ and applying Lemma~\ref{app:stoplemma}\,(i) twice, first for the stopping after $\omega'$ and then for the law of $\omega'$, we obtain the bound $C\,\mathrm{err}_m+C/m$.

\paragraph{The gain.}
The convolution $\nu_{\omega'}*\tilde\zeta$ is a mixture of translates of $\nu_{\omega'}$, so by the concavity of the entropy
\begin{equation}\label{app:concave}
 \bar H_n\bigl(\nu_{\omega'}*\tilde\zeta\bigr)\ge\bar H_n(\nu_{\omega'})-\frac Cn .
\end{equation}
We call the difference $\bar H_n(\nu_{\omega'}*\tilde\zeta)-\bar H_n(\nu_{\omega'})$ the \emph{gain}. By \eqref{app:concave} its negative part is at most $C/n$. For a fixed history, the mean of the gain over the uniform random variables and over the levels $n\le\ell<R_k$ is at most $U_{k,n}(\hat e)$ minus the corresponding mean of $\bar H_n(\nu_{\omega'})$. This bound is measurable in the history. By \eqref{app:budget} and the first inequality of \eqref{app:signal},
\begin{equation}\label{app:gain}
 \limsup_{k\to\infty}\ \EE\,\Bigl(\bar H_n\bigl(\nu_{\omega'}*\tilde\zeta\bigr)-\bar H_n(\nu_{\omega'})\Bigr)_{\!+}\mathbf 1_{\{\ell\ge n\}}\le C\,\mathrm{err}_n+\frac Cn .
\end{equation}
The levels $\ell<n$ have the probability $n/R_k$, which tends to zero as $k\to\infty$.

\subsection{The inverse theorem and the proof that \texorpdfstring{$\delta=1$}{delta = 1}}\label{app:inverse}
\begin{prop}[Dimension one]\label{app:deltaone}
The number $\delta$ of Lemma~\textup{\ref{app:dim}} equals $1$.
\end{prop}
\begin{proof}
Suppose that $\delta<1$. The supports of the signal and of the noise are uniformly bounded. After translating the two measures and applying the same fixed dyadic contraction to both, we may assume that their supports lie in $[0,1)$. This changes the normalized entropies $\bar H_n$ by at most $C/n$ and the normalized increments $H_{t,m}/m$ by at most $C/m$. We use half the value of $\beta_1$ from \eqref{app:noise} after this normalization, so the probability bound there still holds for all sufficiently large $n$. For integers $m,n\ge1$ let
\[
 \mathrm{Def}_{m,n}=\frac1n\sum_{t=0}^{n-1}\Bigl(\delta-\frac{H_{t,m}(\nu_{\omega'})}{m}\Bigr)_{\!+}
\]
be the mean deficit of the signal below $\delta$.

\emph{Step 1: a good outcome exists.} We claim that for every $\varepsilon_1>0$, every sufficiently large $m$ and every $\tau>0$ there are arbitrarily large $n$ and an outcome of the experiment such that
\begin{equation}\label{app:good}
 \bar H_n(\tilde\zeta)>\beta_1,\qquad\bar H_n(\nu_{\omega'})\le\delta+\varepsilon_1,\qquad
 \mathrm{Def}_{m,n}\le\varepsilon_1,\qquad\bar H_n\bigl(\nu_{\omega'}*\tilde\zeta\bigr)-\bar H_n(\nu_{\omega'})<\tau .
\end{equation}
Indeed, choose $m$ so large that the right side of the second inequality of \eqref{app:signal} is less than $\varpi_1\varepsilon_1/4$. Then choose $n$ so large that the right side of the first inequality of \eqref{app:signal} is less than $\varpi_1\varepsilon_1/4$ and the right side of \eqref{app:gain} is less than $\varpi_1\tau/8$, and finally $k$ so large that \eqref{app:noise} holds and the expectation in \eqref{app:gain} is less than $\varpi_1\tau/4$. Recall that $\ell\ge\ell_0(n)\ge n$ on the event of \eqref{app:noise}. If no outcome satisfied \eqref{app:good}, then on this event at least one of the last three inequalities of \eqref{app:good} would fail. By Markov's inequality each of these three failures, restricted to $\ell\ge n$, has probability less than $\varpi_1/4$. Their union has probability less than $\varpi_1$, which contradicts \eqref{app:noise}.

\emph{Step 2: the choice of the parameters.} We apply the inverse theorem of Hochman~\cite[Theorem~2.7]{hoch} to a pair of measures which satisfies \eqref{app:good}. The parameters are chosen in the following order. First $\varepsilon_1<\beta_1(1-\delta)/20$ and $m$ so large that $3/m<\beta_1/8$. Then $\varepsilon<2^{-m}$ so small that $4\varepsilon<\beta_1/8$ and $(1-\varepsilon)^2>(1+\delta)/2$. Finally $\tau$ smaller than the threshold of the inverse theorem for the pair $(\varepsilon,m)$, and $n$ sufficiently large.

\emph{Step 3: the two alternatives.} By the inverse theorem, at all levels $t<n$ except at most $\varepsilon n+C$ of them, one of the following two alternatives holds. For a dyadic cell $D$ of level $t$ with $\mu(D)>0$, let $\mu^D$ be the conditional law on $D$, rescaled affinely to $[0,1)$. Thus $H_{t,m}(\mu)/m=\sum_D\mu(D)\bar H_m(\mu^D)$, with the sum over positive-mass cells. The proportions of components below are weighted by their cell masses. Uniformity means $\bar H_m(\mu^D)>1-\varepsilon$. Either a fraction greater than $1-\varepsilon$ of the components of the signal at the level $t$ are $(\varepsilon,m)$-uniform, or a fraction greater than $1-\varepsilon$ of the components of the noise at the level $t$ give a mass greater than $1-\varepsilon$ to an interval of length $\varepsilon$ in the normalized scale. Such an interval meets at most two cells of depth $m$, and recording whether a point belongs to it costs at most one bit. Hence at a level of the second kind the mean normalized increment of the entropy of the noise over $m$ levels is at most $2/m+2\varepsilon$.

\emph{Step 4: the contradiction.} For a measure on $[0,1)$ the average of $H_{t,m}/m$ over $t<n$ differs from $\bar H_n$ by at most $2m/n$. Since $\bar H_n(\tilde\zeta)>\beta_1$, by Step~3 and the choice of the parameters at least $\beta_1n/2$ levels are of the first kind. At each of them the mean normalized increment of the entropy of the signal is greater than $(1-\varepsilon)^2>(1+\delta)/2$. At the remaining levels the total deficit below $\delta$, divided by $n$, is at most $\mathrm{Def}_{m,n}\le\varepsilon_1$. Therefore
\[
 \bar H_n(\nu_{\omega'})\ge\delta+\frac{\beta_1(1-\delta)}4-\varepsilon_1-\frac{2m}{n}>\delta+\varepsilon_1
\]
for all sufficiently large $n$. This contradicts the second inequality of \eqref{app:good}. Hence $\delta=1$.
\end{proof}

To pass from $\delta=1$ to the graph dimension, we look for scales at which a ball on the graph lies over a single cylinder interval. The projected measure of the tail then controls how much of the cylinder mass lies in the ball.

\subsection{The measure on the graph and the end of the proof}\label{app:graph}
\begin{proof}[Proof of Theorem~\ref{sectionthm}\,\textup{(a)} when $B=E$]
For an environment $e$ let $\mu_e$ be the image of the law of the coded point $\xi_e$ under $x\mapsto(x,F_e(x))$. It is a probability measure on $\Gr(F_e|_{K_e})$. We show that for $\PP$-almost every $e$ its lower local dimension is at least $1+(h-\chi)/\log_2q$ at $\mu_e$-almost every point. By the mass distribution principle this gives \eqref{sectdim}.

\emph{Step 1: a good set of states.} Let $c_q=1/(2q^2)$. Given the environment and the first column, there is an active second column with a different digit, and it has probability at least $p_*$. Hence with probability at least $p_*$ the first two digits of the coded point are different, and then the coded point lies in $[q^{-2},1-q^{-2}]=[2c_q,1-2c_q]$. Fix $0<\varepsilon<1$. By Lemma~\ref{app:dim}, Proposition~\ref{app:deltaone} and Egorov's theorem there are a constant $C_\varepsilon$ and a set of pairs of a state and a point, whose complement has probability less than $p_*$, on which
\[
 \nu_\omega\bigl(B(\Xi,r)\bigr)\le C_\varepsilon\,r^{1-\varepsilon}\qquad\text{for all }0<r\le1 .
\]
Here the bound is first obtained for dyadic radii and then extended to all radii by comparison of neighbouring dyadic radii. The intersection of the two events has positive probability. We call it the \emph{good event}.

\emph{Step 2: a ball at a good time.} Consider the stationary process of Section~\ref{app:proj}, and let $n$ be a time at which the shifted process belongs to the good event. Let $w$ be the word of the first $n$ columns, let $x=l_w(x')$ be the coded point and $\vartheta$ the stationary tilt at time $0$. Since $x'\in[2c_q,1-2c_q]$, a ball of radius $c_qq^{-n}$ on the graph about the point $(x,F_e(x))$ lies over the interval $l_w(I)$. On this ball the function $x\mapsto F_e(x)+\vartheta x$ differs from its value at the centre by at most $(1+|\vartheta|)c_qq^{-n}$. By \eqref{app:aff}, on the event that the first $n$ columns form the word $w$ this function equals $a_w+d_w\,\Xi'$, where $\Xi'$ is the observed ordinate at the state $\omega_w$, which is the stationary state at time $n$. The $\mu_e$-mass of the ball is therefore at most
\[
 p_w\,\nu_{\omega_w}\Bigl(B\Bigl(\Xi',\frac{(1+|\vartheta|)\,c_q\,q^{-n}}{d_w}\Bigr)\Bigr)\le p_w\,C_\varepsilon\Bigl(\frac{(1+|\vartheta|)\,c_q\,q^{-n}}{d_w}\Bigr)^{1-\varepsilon}.
\]
The radius tends to zero uniformly, because $|\vartheta|$ is bounded and $d_w\ge d_-^{\,n}$ with $d_->1/q$.

\emph{Step 3: the local dimension.} Along almost every path, $-\log_2p_w=nh+o(n)$ and $-\log_2d_w=n\chi+o(n)$. By the ergodic theorem the good times have a positive frequency, so consecutive good times $n_1<n_2<\cdots$ satisfy $n_{m+1}/n_m\to1$. Intersect the full-measure events for $\varepsilon=1/j$, $j\ge2$. By Step~2, the monotonicity of the mass of balls between consecutive good times and $\varepsilon\to0$, the lower local dimension of $\mu_e$ at the coded point is at least
\[
 \frac{h+\log_2q-\chi}{\log_2q}=1+\frac{h-\chi}{\log_2q}.
\]

\emph{Step 4: from the stationary process to the sections.} The estimate of Step~3 holds for $\hat\PP$-almost every history. The shift $\hat\sigma$ preserves $\hat\PP$, and the estimate concerns the environment $e$ and the columns $i_n$ with $n\ge0$ only. Disintegrating $\hat\PP$ with respect to $e$ we conclude that for $\PP$-almost every $e$ the estimate holds for almost every sequence of columns, that is, at $\mu_e$-almost every point.
\end{proof}

\subsection{Separation on a set of positive probability}\label{app:recurrent}
We now prove Theorem~\ref{sectionthm}\,\textup{(a)} under the stated separation hypothesis. Assume $h>\chi$. Throughout this subsection $B\subset E$ is measurable, $p=\PP(B)>0$, and \eqref{section:block-gap} is assumed for $e\in B$ and every $t\in J_*$. All active maps preserve $J_*$ in every environment. The constants $L,\gamma$ are fixed. Write $\kappa_-=1/(qd_+)$ and $\kappa_+=1/(qd_-)$. Thus $0<\kappa_-\le S_{e,i}'\le\kappa_+<1$ on every active branch. The stationary processes, measures and entropy experiments below are those of Section~\ref{app:sections}.

\paragraph{The conditional small-ball estimate.}
There is a deterministic $\theta>0$ such that for almost every $e$ there is a finite $C(e)$ with
\[
  \sup_x\eta_e(B(x,r))\le C(e)r^\theta\qquad(0<r\le1).
\]
Here $B(x,r)$ denotes a ball in $\R$. To see this, choose $K\ge L$ so that $\kappa_+^{K-L}\operatorname{diam}J_*<\gamma/4$, and put $a=\kappa_-^K$, $b=1-p_*^K$, and $r_0=\min\{1,\gamma/8\}$. Both $a$ and $b$ lie in $(0,1)$, since each environment has at least two active columns. Let $M_e(r)=\sup_x\eta_e(B(x,r))$. For $0<r\le r_0$, conditioning on the last $K$ columns gives
\[
 M_e(r)\le b^{\mathbf1_B(\sigma^{-L}e)}M_{\sigma^{-K}e}(r/a).
\]
Indeed, if $\sigma^{-L}e\in B$, the common prefix of length $K-L$ and the two separated words of length $L$ in the proof of Lemma~\ref{app:holder} give two images of $J_*$ at distance greater than $\gamma/2$. One misses the ball, and its word has conditional probability at least $p_*^K$. At other blocks use total probability one. In either case all preimages have radius at most $r/a$, and the past columns before the block have law determined by $\sigma^{-K}e$.

For $r_0a^n<r\le r_0a^{n-1}$, $n\ge1$, iteration gives
\[
 M_e(r)\le b^{N_n(e)},\qquad N_n(e)=\sum_{j=0}^{n-1}\mathbf1_B(\sigma^{-L-jK}e).
\]
Grouping the coordinates into consecutive $K$-tuples identifies $\sigma^{-K}$ with a backward Bernoulli shift, so $\sigma^{-K}$ is ergodic. Birkhoff's theorem gives $N_n(e)/n\to p$ almost surely, including when $B$ depends on the entire environment. Hence $N_n(e)\ge pn/2$ eventually. Taking $\theta=(p/2)\log b/\log a>0$ gives the estimate. A measurable prefactor is obtained from the first $n_0(e)$ beyond which this last inequality always holds, for example $C(e)=r_0^{-\theta}a^{-\theta n_0(e)}$ on the conull set of convergence.

\paragraph{Entropy at the fine scale.}
Choose $a_*$ as in Lemma~\ref{app:coefflemma} with this deterministic $\theta$. Conditional on $e$, the exceptional tilts in its proof form a finite union of intervals. Its conditional probability is bounded by
\[
 \min\{1,\ C' C(e)q^{2k}(2^{-a_*k}q^k)^\theta\}
\]
for all sufficiently large $k$, with deterministic $C'$. This bound tends to zero almost surely and is at most one. For almost every $e$, the conditional loss of fine entropy is therefore $o(k)$, since the word carries at most $k\log_2q$ bits. Given $e$, the word entropy and the mean of $-\log_2d_w$ are sums of the corresponding one-step quantities along $e,\ldots,\sigma^{k-1}e$. By the ergodic theorem they are $kh+o(k)$ and $k\chi+o(k)$, respectively. Disclosing the bin costs $O(\log k)$ bits as in Lemma~\ref{app:coefflemma}. Thus its fine and coarse estimates hold conditional on almost every $e$, with errors $o(k)$. The telescoping argument of Lemma~\ref{app:cells}, now conditional on $e$, gives deterministic $\beta,\varpi>0$ such that, for each fixed $n\ge1$ and almost every $e$, the conditional probability of $H_{\ell+n}(\zeta)>\beta n$ is at least $2\varpi$ for all sufficiently large $k$. The threshold in $k$ may depend on $e$ and $n$.

\paragraph{Four cylinders on a set of large measure.}
For each $\epsilon>0$ choose $m$ such that
\[
 E_m=\bigcup_{j=0}^m\sigma^{-j}B,\qquad \PP(E_m)>1-\epsilon .
\]
This follows from ergodicity and $p>0$. The window $m$ may depend on the return-time law of $B$. For $e'\in E_m$ take $0\le j\le m$ with $\sigma^je'\in B$. For each $t\in J_*$ prepend any common active prefix of length $j$. Its image of $t$ lies in $J_*$. At $\sigma^je'$ apply the gap of length $L$, then append the same active suffix of length $m-j$ to both words. Such a suffix exists since the active columns at each time depend only on the environment. The derivative of its tilt map is at least $\kappa_-^{m-j}$. Thus at $e'$ the gap holds for length $m+L$ with constant $\gamma\kappa_-^m$, uniformly in $e'\in E_m$ and $t\in J_*$. The proof of Lemma~\ref{app:fourlemma} uses the gap only at its starting environment: its two secants elsewhere require only two active columns. Applying that proof with these constants gives common $k_0,\varpi_0,C$ for every $e'\in E_m$.

\paragraph{The noise event and the dimension.}
Choose the window with $\epsilon=1/4$. For sufficiently large fixed $n$, put $\beta_1=\beta/8$ and let $F_k(e)$ be the conditional probability of $\bar H_n(\tilde\zeta)>\beta_1$ given $e$. Discarding $\ell<\ell_0(n)$ costs at most $\ell_0(n)/R_k$ even conditional on $e$. Hence for almost every $e$ and all sufficiently large $k$, whenever $\sigma^ke\in E_m$ the conditional prefix estimate of Lemma~\ref{app:noiselemma} gives $F_k(e)\ge\varpi\varpi_0$. Indeed, at least $\varpi$ of the conditional mass is in large-entropy cells at eligible levels, and the prefix succeeds there with probability at least $\varpi_0$.

Let $H_k=\{e:\sigma^ke\notin E_m\ \text{or}\ F_k(e)\ge\varpi\varpi_0\}$. By the preceding eventual bound, $\mathbf1_{H_k^c}\to0$ almost surely. Dominated convergence gives $\PP(H_k)\to1$, hence $\PP(H_k)\ge3/4$ for large $k$. Stationarity gives $\PP(\sigma^{-k}E_m)>3/4$. The union bound gives $\PP(H_k\cap\sigma^{-k}E_m)\ge \PP(H_k)+\PP(\sigma^{-k}E_m)-1\ge1/2$. Integrating $F_k$ over this intersection gives a noise probability of at least $\varpi\varpi_0/2$. Since $\Pr(\ell<\ell_0(n))\to0$, this proves \eqref{app:noise} for every $0<\varpi_1<\varpi\varpi_0/2$. The entropy comparison, convolution and graph-mass estimates in Sections~\ref{app:budgetsec}--\ref{app:graph} use separation only through these conclusions. They give \eqref{sectdim} under $h>\chi$. The deduction in Section~\ref{sec:setting} now gives part~\textup{(b)}.

\section{The dimension formula at all pressures}\label{sec:allpressure}

The argument in Section~\ref{app:sections} used $h>\chi$ to extract a positive amount of entropy. We now refine the estimate at the coarse scale. The cost of the observed ordinate is governed by the dimension of its law. This also covers graphs over sparse digit sets.

Put $Q=\log_2q$ and define
\[
 P(s)=\EE\log_2\sum_{i\in\cC(e)}
 \begin{cases}
  d_i(e)^s,&0\le s\le1,\\
  d_i(e)q^{1-s},&1\le s\le2 .
 \end{cases}
\]
The two expressions agree at $s=1$, with $P(1)=P$. The function is continuous and strictly decreasing by the uniform bounds, $P(0)\ge1$ and $P(2)\le\log_2d_+<0$. Denote its unique zero by $s_*$. This is the singular value pressure. Indeed the matrix for a word of length $n$ has diagonal entries $q^{-n},d_w$ and lower left entry $d_w S_{e,w}(0)$. Hence its larger singular value is comparable to $d_w$ uniformly in $w$, and the determinant gives the other one comparable to $q^{-n}$. The pressure sum for the two diagonal weights factors over time. Taking normalized logarithms and using the ergodic theorem gives $P(s)$. Write $\mu_e$ for the graph measure of Section~\ref{app:graph}.

\begin{maintheorem}[Graph measures and sets]\label{allpressure}
Assume all hypotheses of Theorem~\ref{sectionthm}, with no restriction on $P$ or on $h-\chi$. For each admissible choice of column probabilities, the tilted projection $\nu_\omega$ is exact dimensional for $\Pi$-almost every stationary state, with dimension
\[
                  \delta=\min\{1,h/\chi\}.
\]
For almost every $e$ the measure $\mu_e$ is exact dimensional of dimension
\begin{equation}\label{lyapR}
 \frac{h+\delta(Q-\chi)}{Q}
      =\min\left\{\frac h\chi,\,1+\frac{h-\chi}{Q}\right\}.
\end{equation}
For almost every $e$ the set satisfies
\[
                       \HH G_e=\BB G_e=s_* .
\]
In particular $P=0$ gives dimension one. When $P<0$ the dimension is the root of $\EE\log_2\sum_i d_i(e)^s=0$ in $(0,1)$.
\end{maintheorem}

\begin{proof}
\emph{The coarse entropy of the observation.}
The stationary construction and Lemmas~\ref{app:dim} and~\ref{app:stoplemma} require neither $h>\chi$ nor separation at every environment. The formula for $\delta$ in Step~3 of Lemma~\ref{app:dim} gives $\delta\le h/\chi$ since the Radon--Nikodym derivatives there are at most one. Suppose that $\delta<\min(1,h/\chi)$. We will get a contradiction using $h-\chi\delta>0$.

Fix $\omega$ in the experiment of Section~\ref{app:coeff}. Let $L_k=(j,\lfloor\mathbf a_w\rfloor)$, with the floor taken coordinatewise, and let $p(L_k)$ denote the mass of the observed label under the future law at $\omega$. For any two countable labels $L,U$ with respective masses $p,q$, summation over the values of $L$ gives
\[
             \Pr\{p(L)<c\,q(L)\}\le c\qquad(c>0).
\]
Apply this with $L=L_k$ and with $U$ ranging over
$(i,\lfloor 2^i\Xi\rfloor+u_0,u_1,u_2)$ for $0\le i<k^2$ and integer triples $u$ in a fixed bounded box. For $c=2^{-\varepsilon k}$ the sum of the exceptional probabilities is finite. Thus almost surely all comparisons hold for all large $k$.

Indeed $j=O(k)$, and for every observation within $d_w$ of the sampled $\Xi$, one of the labels $U$ with $i=j$ equals the sampled $L_k$. This follows from~\eqref{app:obs} and~\eqref{app:coefbounds}, since $2^jd_w\le1$ and the tail graph and tilts are bounded. Hence
\[
 \nu_\omega(B(\Xi,d_w))\le C\,2^{\varepsilon k}p(L_k).
\]
By exact dimensionality and $-k^{-1}\log_2d_w\to\chi$, the limsup of $-k^{-1}\log_2 p(L_k)$ is at most $\chi\delta+\varepsilon$. The conditional information of the unit cube given $j$ is nonnegative and bounded by $-\log_2p(L_k)\le-\log_2p_w=O(k)$ uniformly. Average over paths and states, then let $\varepsilon\downarrow0$. This gives
\begin{equation}\label{coarseR}
                   \EE H_0(\Theta)\le k\chi\delta+o(k).
\end{equation}

\emph{Fine entropy and recurrence.}
Take the deterministic exponent $\theta$ from Section~\ref{app:recurrent} and choose $a_*$ as in Lemma~\ref{app:coefflemma}. Its fine-scale argument is unchanged. For almost every $e$ the conditional exceptional probability tends to zero by the bound in Section~\ref{app:recurrent}. Dominated convergence gives the same conclusion after averaging. The entropy loss is at most that probability times $kQ$, plus the $O(\log k)$ cost of the bin. Hence $\EE H_{R_k}(\Theta)\ge kh-o(k)$. By the telescoping inequality in Lemma~\ref{app:cells},
\[
 \EE\frac{H_{\ell+n}(\zeta)}{n}
 \ge \frac{h-\chi\delta}{a_*}-o(1)-\frac{3n}{a_*k}.
\]
As the random variable on the left before averaging is in $[0,3]$, there are constants $\beta,\varpi>0$ independent of $n$ such that
$\Pr\{H_{\ell+n}(\zeta)>\beta n\}>\varpi$ for each fixed $n$ and all sufficiently large $k$.

Choose the return window \emph{after} fixing $\varpi$. Choose $m$ with $\PP(E_m^c)<\varpi/4$, where $E_m=\bigcup_{j=0}^m\sigma^{-j}B$. On $E_m$ the four cylinders have common constants $k_0,\varpi_0,C$ by Section~\ref{app:recurrent}. Next choose $\ell_0(n)$ as in Lemma~\ref{app:noiselemma}. For fixed $n$ and sufficiently large $k$,
\[
 \Pr\{H_{\ell+n}(\zeta)>\beta n,\ \sigma^k e\in E_m,\ \ell\ge\ell_0(n)\}
 >\varpi/2 .
\]
This follows by subtracting $\PP(E_m^c)$ and $\ell_0(n)/R_k$. Conditional on these data the independent tail in \textup{(X5)} hits a successful prefix with probability at least $\varpi_0$ for large $n$, by Steps~2 and~3 of Lemma~\ref{app:noiselemma}. This gives~\eqref{app:noise} with $\beta_1=\beta/8$ and $\varpi_1=\varpi\varpi_0/3$.

The entropy budget in Section~\ref{app:budgetsec} uses stationarity, the stopped-state bound and the entropy convergence of Lemma~\ref{app:dim}. It is valid for this $\delta$ without a comparison between $h$ and $\chi$. We have thus recovered the inputs to Steps~1--4 of Proposition~\ref{app:deltaone}. They contradict $\delta<1$. This proves the asserted projection formula.

\emph{The graph measure.}
For the lower local dimension repeat Section~\ref{app:graph} with exponent $\delta-\varepsilon$ in the good event, taking $0<\varepsilon<\delta$. The good times still have positive frequency. At those times the bound on the ball mass is
\[
        C_\varepsilon' p_w(q^{-n}/d_w)^{\delta-\varepsilon}.
\]
Since $-\log_2 p_w=nh+o(n)$ and $-\log_2 d_w=n\chi+o(n)$ almost surely, the negative binary logarithm of this bound is
\[
  n\bigl[h+(\delta-\varepsilon)(Q-\chi)\bigr]+o(n).
\]
Consecutive good times have ratio tending to one. Interpolating between them, dividing by $nQ$ and letting $\varepsilon\downarrow0$ along a sequence gives the lower bound in~\eqref{lyapR} after disintegration. The identity there uses $0<\chi<Q$.

For the reverse local estimate use the same typical prefixes. The cylinder of $w$ has mass at least $p_w$ and diameter at most $C d_w$. This gives upper local dimension at most $h/\chi$. For a second estimate, divide its vertical range into $L_n=\lceil 2^{n(Q-\chi)}\rceil$ equal parts. Conditionally on the prefix, the parts of conditional mass less than $1/(n^2 L_n)$ have total conditional mass at most $n^{-2}$. By Borel--Cantelli, almost every path eventually lies in a part of mass at least $p_w/(n^2 L_n)$ at every $n$. Its diameter is at most $q^{-n}+C d_w/L_n=2^{-nQ+o(n)}$. The negative binary logarithm of the mass is at most $n(h+Q-\chi)+o(n)$. Interpolation gives the second upper bound in~\eqref{lyapR}. In both estimates radii $2^{-n\beta+o(n)}$ suffice, since for each $0<\varepsilon<\beta$ one may enlarge them to $2^{-n(\beta-\varepsilon)}$ and then let $\varepsilon\downarrow0$.

\emph{The set.}
Put $u=\min(1,s_*)$, $v=s_*-u$. The probabilities
\[
          p_i(e)=d_i(e)^u\Big/\sum_j d_j(e)^u
\]
are uniformly positive on active columns. They leave the base law and coded sets unchanged and give $h=u\chi+vQ$ by the pressure equation. In either regime~\eqref{lyapR} now gives $s_*$, proving the Hausdorff lower bound.

For the upper bound write $a=q^{-1}$ and $Z(e)=\sum_i d_i(e)^u a^v$. Fix $\varepsilon>0$. Since $\EE\log Z=0$ and $d_+<1$, almost surely
\[
 K(e)=\sup_{n\ge0}\prod_{j=0}^{n-1}\bigl[ Z(\sigma^je)d_+^\varepsilon\bigr]<\infty .
\]
Measure lengths in units of $r$, starting with $(x,y)=(r^{-1},r^{-1})$. At a child replace $(x,y)$ by $(ax,d_i y)$. The graph piece has width at most $x$ and height at most $Cy$ by the uniform tilt bound. Stop when $y\le 1/a$, or when $u=1$ and $x\le 1/a$. All paths stop by uniform contraction. At stopping, $y\ge1$ and also $x\ge1$ if $v>0$. In the first case a bounded number of unit squares suffices, and in the second $O(y)$ suffice. Both costs are $O(y^{u+\varepsilon}x^v)$. The sum of this weight over the children is at most its parent value times $Z(\sigma^je)d_+^\varepsilon$ at depth $j$. Dividing by the product of these factors up to the current depth gives a weight whose sum cannot increase upon subdivision. Thus the stopped cover costs at most $C K(e)r^{-s_*-\varepsilon}$. Let $\varepsilon\downarrow0$ along a sequence.
\end{proof}

\paragraph{A sparse example.}
Take the Cantor example of Section~\ref{sec:examplesR} with independent equiprobable factors $2/5$ and $1/2$. Here $P<0$ and $P(s)=1-\tfrac{s}{2}\log_2 5$ for $0\le s\le1$. The common dimension is $2/\log_2 5$. With the constant factor $1/2$ one obtains the critical case $s_*=1$. Both examples satisfy the one-step gap.

\paragraph{Optimization and sections.}
For a fixed row law write $D(p)$ for the dimension in~\eqref{lyapR} as a function of the conditional column law. Then
\[
  s_*=\max_p D(p),\qquad
  p_i^*(e)=\frac{d_i(e)^{\min(s_*,1)}}{\sum_j d_j(e)^{\min(s_*,1)}} .
\]
Indeed each graph measure is supported on $G_e$, and the displayed choice attains $s_*$ by the proof above and the identity $h-\chi=P$ in Section~\ref{sec:setting} for the supercritical choice. It is the only maximizing law up to null sets. For $s_*\le1$ the mean relative entropy of $p$ with respect to $p^*$ equals $s_*\chi-h$, and for $s_*>1$ it equals $P-(h-\chi)$. In each case $D(p)=s_*$ forces the corresponding quantity to vanish.

In the setting of Theorem~\ref{surfaceblocks}, drop the assumption $h>\chi$ and retain the other hypotheses. Then
\[
                       \HH G\ge\hrow/Q+s_* .
\]
Indeed, $K_e$ is independent of the positive column weights. In the proof of Theorem~\ref{surfaceblocks} use Theorem~\ref{allpressure} to take $\asec=s_*$ in the slicing argument. For a single row the inclusion suffices.

\section{Projections in every direction}\label{sec:every}
In Theorem~\ref{allpressure} the tilt is drawn from its stationary law. We now pass to all initial tilts. The set of environments of full probability will work for the entire family of directions. Write $\pi_t(x,y)=y+tx$ for $t\in\R$ and $\pi_\infty(x,y)=x$. Up to a nonzero scalar these are all nonzero real linear functionals on the plane.

\begin{maintheorem}[Simultaneous projections]\label{everyprojection}
Under the hypotheses of Theorem~\ref{allpressure}, fix the column probabilities. For almost every $e$, all the projected measures $(\pi_t)_*\mu_e$ are exact dimensional, with dimensions
\[
  \dim\big((\pi_t)_*\mu_e\big)=
    \begin{cases}
       \min\{1,h/\chi\},& t\in\R,\\
       h/Q,&t=\infty .
    \end{cases}
\]
On this same set of environments, simultaneously for all $t\in\R\cup\{\infty\}$, we have
\[
 \HH\pi_t G_e=\BB\pi_t G_e=
 \begin{cases}
  \min\{1,s_*\},&t\in\R,\\
  \EE\log_q|\cC(e)|,&t=\infty .
 \end{cases}
\]
\end{maintheorem}

\begin{proof}
\emph{Choosing the environments.}
Use the two-sided stationary process in Section~\ref{app:proj}. Let
\[
 f_m(\omega)=\bigl|\bar H_m(\nu_\omega)-\delta\bigr|,\qquad
 \delta=\min\{1,h/\chi\}.
\]
By Lemma~\ref{app:dim} and Theorem~\ref{allpressure}, $\int f_m\,d\Pi\to0$. Apply the ergodic theorem simultaneously to the countably many $f_m$ and to the information and contraction observables. By disintegration there is a conull set of environments $e$ such that one can fix a past tilt $\vartheta\in J_*$ for which all these conclusions hold for almost every future path. Here the future column law given $e$ is independent of the past. Fix such an $e$ and $\vartheta$ before choosing the direction $t$.

Write $w_j$ for the prefix stopped at dyadic level $j$ as in~\eqref{app:stopped}, of length $n_j$. For the process started at $\vartheta$ one has, almost surely for each $m$,
\begin{equation}\label{pathstop}
 \limsup_{J\to\infty}\frac1J\sum_{j=0}^{J-1}f_m(\omega_{n_j})
              \le C\int f_m\,d\Pi .
\end{equation}
Indeed, $j/(-\log_2d_-)\le n_j\le1+j/(-\log_2d_+)$ and each time occurs at most $1+\lceil-\log_2d_-\rceil$ times. Apply the ergodic theorem to the resulting bound by an ordinary sum of nonnegative terms.

\emph{Conditional information on a translated grid.}
Fix an arbitrary $t\in\R$, put $Z=F_e(\xi_e)+t\xi_e$ and write $\nu$ for its law. Let $\mathcal F_j$ be the finite partition by $w_j$. Given $w_j$, write
\[
   Z=b_j+d_{w_j}\bigl(F_{\sigma^{n_j}e}(x')+t_jx'\bigr),
         \qquad t_j=S_{e,w_j}(t)
\]
by iterating the recursion. Here $x'$ is the tail coordinate, and $b_j$ is fixed by the prefix. The tilt maps contract distances by at most $\kappa<1$. Hence
\[
 |t_j-S_{e,w_j}(\vartheta)|\le\kappa^{n_j}|t-\vartheta|,\qquad
                      |Z-b_j|\le K2^{-j}
\]
with $K\ge1$ depending on $t$ and the uniform bounds. Translate the dyadic grid by $v\in[0,1]$ at every generation. Write $D_j(z)$ for the half-open cell containing $z$, $I_j=-\log_2\nu(D_j(Z))$ and
\[
           X_j=\min\{I_{j+m}-I_j,2m\}\qquad(m\ge1).
\]
Fix an atom of $\mathcal F_j$ of positive probability and let $\xi$ denote the conditional law of $Z$ on this atom. We claim, for fixed $m$ and all sufficiently large $j$, that
\begin{equation}\label{movingestimate}
  \EE[X_j\mid\mathcal F_j]\ge H_m(\nu_{\omega_{n_j}})-C_t .
\end{equation}
Indeed, for each parent $D$ of generation $j$ with $\xi(D)>0$ let $p_E=\xi(E)/\xi(D)$ and $q_E=\nu(E)/\nu(D)$ for its descendants $E$ at generation $j+m$. The latter ratios exist since $\xi\ll\nu$. On $E$ the clipped information is $-\log_2\max(q_E,2^{-2m})$. The weights inside the logarithm sum to at most $1+2^{-m}$. The entropy inequality gives an average of at least $H(p)-\log_2(1+2^{-m})$ under $p$. Averaging over parents gives the entropy increment of $\xi$ up to a loss of at most one bit.

The support of $\xi$ meets $O_t(1)$ parents by the bound on $|Z-b_j|$. At the fine scale, rescaling by $d_{w_j}$ changes the mesh to a length comparable with $2^{-m}$ by~\eqref{app:stopped}. Moreover $\kappa^{n_j}|t-\vartheta|\le2^{-m}$ for large $j$, uniformly in the prefixes. Coupling by the same tail, each fine cell then allows only a bounded number of level-$m$ cells for the stationary observation. This proves~\eqref{movingestimate}, uniformly in $v$.

\emph{From conditional information to local dimension.}
The cell of $Z$ need not be determined by $w_{j+m}$. Put $l_j=4(1+\lfloor\log_2(j+2)\rfloor)$. For fixed $Z$ the set of translations for which $Z$ is within $2K2^{-j-l_j}$ of a level-$(j+m)$ boundary has length at most $4K2^{m-l_j}$. This is summable in $j$. By Fubini and Borel--Cantelli choose one $v$ for which almost every path avoids these boundaries eventually, simultaneously for all $m$. On such a path the entire atom of $\mathcal F_{j+l_j}$ lies in the same fine cell under $Z$, so $X_j=\EE[X_j\mid\mathcal F_{j+l_j}]$ eventually.

Set $Y_j=\EE[X_j\mid\mathcal F_{j+l_j}]-\EE[X_j\mid\mathcal F_j]$. These variables are bounded by $2m$ in absolute value and $\EE[Y_iY_j]=0$ for $i+l_i\le j$ with $i<j$. Thus the second moment of their sum up to $J$ is $O_m(J\log(J+2))$. Chebyshev and Borel--Cantelli along $J=n^2$, followed by interpolation using boundedness, show that the averages of $Y_j$ tend to zero almost surely. The same holds for $X_j-\EE[X_j\mid\mathcal F_j]$. By monotonicity of $I_j$,
\[
 m I_{J+m}\ \ge\ \sum_{j=0}^{J-1}(I_{j+m}-I_j)
                       \ \ge\ \sum_{j=0}^{J-1} X_j .
\]
Divide by $mJ$ and use the convergence of the centred averages. By~\eqref{movingestimate} and $\bar H_m(\nu_{\omega_{n_j}})\ge\delta-f_m(\omega_{n_j})$,
\[
 \frac{I_{J+m}}{J}\ge\delta-\frac1J\sum_{j=0}^{J-1}f_m(\omega_{n_j})-\frac{C_t}{m}+o(1)
 \qquad(J\to\infty,\ m\ \text{fixed}).
\]
Since $(J+m)/J\to1$, \eqref{pathstop} gives
\[
       \liminf_{J\to\infty} I_J/J
         \ge \delta-C\int f_m\,d\Pi-C_t/m .
\]
Let $m\to\infty$. To pass to balls, let $D_j^+$ be the union of a cell and its two neighbours. The total $\nu$-mass of cells with $\nu(D_j^+)>2^{\varepsilon j}\nu(D_j)$ is at most $3\cdot2^{-\varepsilon j}$ by bounded overlap. Borel--Cantelli and $B(Z,2^{-j})\subset D_j(Z)^+$ now give lower local dimension at least $\delta$ after letting $\varepsilon\downarrow0$.

For the upper local dimension use ordinary prefixes $w$ of length $n$. The image of the corresponding cylinder has diameter at most $2K d_w$ and mass at least $p_w$. Along almost every path the information and contraction rates give upper local dimension at most $h/\chi$, by the bounded ratios of consecutive radii. The ambient upper bound one holds almost everywhere as well. Indeed at mesh $2^{-n}$ only $O_t(2^n)$ cells are needed, so the cells of mass below $2^{-n(1+\varepsilon)}$ have summable total mass over $n$. This proves exact dimensionality. The pathwise exceptional set in the conditional information argument may depend on $t$. The environment was fixed before $t$ was chosen, so the measure assertion holds for all finite $t$ at this same $e$.

\emph{The horizontal coordinate and the sets.}
For the horizontal measure each length-$n$ cylinder has width $q^{-n}$ and mass $p_w$, giving upper local dimension at most $h/Q$. At the positive-frequency times of Section~\ref{app:graph} when the tail coordinate is in $[q^{-2},1-q^{-2}]$, a ball of radius $q^{-n}/(2q^2)$ lies strictly inside the cylinder interval and has mass at most $p_w$. These times have consecutive ratios tending to one. The corresponding ergodic assertion can be included in the initial countable list. It gives the matching lower local dimension.

Apply the measure conclusion to the maximizing column law of Section~\ref{sec:allpressure} for the finite tilts. Its projected dimension is $\min(1,s_*)$. The upper box bound follows from Theorem~\ref{allpressure} and Lipschitz continuity of $\pi_t$. For the horizontal projection choose uniform column weights and use the cover by $\prod_{j=0}^{n-1}|\cC(\sigma^je)|$ intervals of length $q^{-n}$. The ergodic theorem gives the upper box bound and the horizontal measure gives the lower bound. Only finitely many additional conull sets of environments were intersected.
\end{proof}

\begin{samepage}
\section*{Acknowledgements}
\noindent\textit{AI disclosure.}
AI tools were used to explore proof strategies, develop and refine the arguments for Theorems~\ref{fullgrid}--\ref{everyprojection}, and construct the accompanying formal proofs. The author personally verified all mathematical arguments and checked the references against the original sources, and assumes full responsibility for the results and their presentation. ChatGPT, Codex and Claude also assisted with drafting, restructuring, editing and \LaTeX{} typesetting.\par\nopagebreak
\medskip\noindent\textit{Competing interests.} The author declares no competing interests.\par\nopagebreak
\medskip\noindent\textit{Data and code availability.} The results are theoretical and involve no empirical data. All theorems, propositions and lemmas in this paper, as well as the results in every example, have formal proofs checked in Lean~4.35.0. Supplementary material~1 contains the source files, an index of statements and instructions for verification. The formalization uses Mathlib, the PFR library for Shannon entropy~\cite{pfr} and, for Proposition~\ref{app:deltaone}, code by Kogler and Kittle~\cite{kklean}.\par
\end{samepage}


\begingroup\small\begin{thebibliography}{99}\setlength{\itemsep}{5pt}\setlength{\parsep}{0pt}
\raggedright
\bibitem{bhr} B. Bárány, M. Hochman and A. Rapaport. \href{https://doi.org/10.1007/s00222-018-00849-y}{Hausdorff dimension of planar self-affine sets and measures}. \emph{Invent. Math.} \textbf{216} (2019), 601--659. The proposition number refers to \href{https://arxiv.org/abs/1712.07353}{arXiv:1712.07353}.
\bibitem{bkk} B. Bárány, A. Käenmäki and I. Kolossváry. Projections of self-affine sets onto lines. Preprint (2026). \href{https://arxiv.org/abs/2607.14740}{arXiv:2607.14740}.
\bibitem{bkr} B. B\'ar\'any, A. K\"aenm\"aki and M. Rams. Self-affine sponges with random contractions. \emph{Probab. Theory Related Fields} (2026). \href{https://doi.org/10.1007/s00440-026-01509-6}{doi:10.1007/s00440-026-01509-6}.
\bibitem{brs} B. Bárány, M. Rams and K. Simon. Dimension of the repeller for a piecewise expanding affine map. \emph{Ann. Acad. Sci. Fenn. Math.} \textbf{45} (2020), 1135--1169.
\bibitem{pfr} Y. Dillies, T. Tao et al. Formalization of the polynomial Freiman--Ruzsa conjecture of Marton. Lean~4 source code (2023). \href{https://github.com/teorth/pfr}{github.com/teorth/pfr}.
\bibitem{fh} D.-J. Feng and H. Hu. Dimension theory of iterated function systems. \emph{Comm. Pure Appl. Math.} \textbf{62} (2009), 1435--1500. \href{https://doi.org/10.1002/cpa.20276}{doi:10.1002/cpa.20276}.
\bibitem{fx} D.-J. Feng and Y.-H. Xie. Dimensions of orthogonal projections of typical self-affine sets and measures. \href{https://arxiv.org/abs/2502.04000}{arXiv:2502.04000}.
\bibitem{gm} Y. Gu and J. J. Miao. Dimension theory of non-autonomous iterated function systems. \href{https://arxiv.org/abs/2309.08151}{arXiv:2309.08151} (2024).
\bibitem{hoch} M. Hochman. \href{https://doi.org/10.4007/annals.2014.180.2.7}{On self-similar sets with overlaps and inverse theorems for entropy}. \emph{Ann. of Math.} (2) \textbf{180} (2014), 773--822.
\bibitem{kklean} C. Kogler and S. Kittle. A Lean formalization of the exact overlaps conjecture in dimension one. Lean~4 source code (2026). \href{https://github.com/ckkogler/exact-overlaps-one-dim-lean}{github.com/ckkogler/exact-overlaps-one-dim-lean}. It accompanies S. Kittle and C. Kogler, The exact overlaps conjecture for self-similar measures on the real line, \href{https://arxiv.org/abs/2610.10511}{arXiv:2610.10511}.
\bibitem{malysz-nfif} R. Ma{\l}ysz. Dimensions of graphs of vector-valued affine fractal interpolation functions and of their linear images. Preprint (2026). \href{https://arxiv.org/abs/2611.33516v2}{arXiv:2611.33516v2}.
\bibitem{combined} R. Ma{\l}ysz. Affine recursions in random environments and the Hausdorff dimension of fractal interpolation surfaces. Preprint, version~2, 7 December 2026. \href{https://arxiv.org/abs/2612.03757v2}{arXiv:2612.03757v2}.
\bibitem{ms} I. D. Morris and C. Sert. Projections of self-affine fractals. \emph{Invent. Math.} (2026). \href{https://doi.org/10.1007/s00222-026-01439-z}{doi:10.1007/s00222-026-01439-z}.
\bibitem{rapaport} A. Rapaport. The exact overlaps conjecture for diagonal self-affine sets. Preprint (2026). \href{https://arxiv.org/abs/2612.02048}{arXiv:2612.02048}.
\bibitem{urb} M. Urba\'{n}ski. Countable alphabet non-autonomous self-affine sets. In \emph{Fractals, Wavelets, and their Applications}, Springer Proc. Math. Stat. \textbf{92} (Springer, 2014), 129--145. \href{https://doi.org/10.1007/978-3-319-08105-2_7}{doi:10.1007/978-3-319-08105-2\_7}.
\end{thebibliography}\endgroup
\end{document}